\documentclass[reqno, 12pt]{amsart}
\usepackage{amsmath,amssymb,amsthm}
\usepackage{dsfont}
\usepackage{mathrsfs}
\usepackage{enumitem}
\usepackage{microtype}
\usepackage[a4paper,margin=26mm]{geometry}
\usepackage[pdfstartview=FitH, pdfborder={0 0 0}, colorlinks=true, citecolor=blue, linkcolor=blue]{hyperref}
\usepackage{aliascnt}

\theoremstyle{plain}
\newtheorem{theorem}{Theorem}[section]

\newaliascnt{conjecture}{theorem}

\aliascntresetthe{conjecture}

\newaliascnt{corollary}{theorem}
\newtheorem{corollary}[corollary]{Corollary}
\aliascntresetthe{corollary}

\newaliascnt{lemma}{theorem}
\newtheorem{lemma}[lemma]{Lemma}
\aliascntresetthe{lemma}

\newaliascnt{proposition}{theorem}
\newtheorem{proposition}[proposition]{Proposition}
\aliascntresetthe{proposition}

\theoremstyle{definition}
\newaliascnt{definition}{theorem}

\aliascntresetthe{definition}

\theoremstyle{remark}
\newaliascnt{remark}{theorem}
\newtheorem{remark}[remark]{Remark}
\aliascntresetthe{remark}

\numberwithin{equation}{section}

\newcommand{\Sq}{\operatorname{Sq}}
\newcommand{\Tor}{\operatorname{Tor}}
\newcommand{\pr}{\operatorname{pr}}
\newcommand{\Sym}{\operatorname{Sym}}
\newcommand{\SO}{\operatorname{SO}}
\newcommand{\im}{\operatorname{im}}
\newcommand{\Ann}{\operatorname{Ann}}
\newcommand{\Z}{\mathbb Z}
\newcommand{\Q}{\mathbb Q}
\newcommand{\R}{\mathbb R}
\newcommand{\F}{\mathbb F}

\hypersetup{urlcolor=blue,pdftitle={On Grove's double soul conjecture}}

\begin{document}
\title{On Grove's double soul conjecture}

\author[J.~Ge]{Jian Ge}
\address[J.~Ge]{School of Mathematical Sciences, Laboratory of Mathematics and Complex Systems, Beijing Normal University, Beijing 100875, P. R. China.}
\email{jge@bnu.edu.cn}

\author[J.~Q.~Ge]{Jianquan Ge}
\address[J.~Q.~Ge]{School of Mathematical Sciences, Laboratory of Mathematics and Complex Systems, Beijing Normal University, Beijing 100875, P. R. China}
\email{jqge@bnu.edu.cn}

\author[C.~Qian]{Chao Qian}
\address[C.~Qian]{School of Mathematical Sciences and Statistics, Beijing Institute of Technology, Beijing 100081, P. R. China.}
\email{6120150035@bit.edu.cn}

\author[H.~X.~Tan]{Huixin Tan}
\address[H.~X.~Tan]{School of Mathematical Sciences, Laboratory of Mathematics and Complex Systems, Beijing Normal University, Beijing 100875, P. R. China.}
\email{hxtan@mail.bnu.edu.cn}

\author[Z.~Z.~Tang]{Zizhou Tang}
\address[Z.~Z.~Tang]{Chern Institute of Mathematics \& LPMC, Nankai University, Tianjin 300071, P. R. China.}
\email{zztang@nankai.edu.cn}

\author[W.~J.~Yan]{Wenjiao Yan}
\address[W.~J.~Yan]{School of Mathematical Sciences, Laboratory of Mathematics and Complex Systems, Beijing Normal University, Beijing 100875, P. R. China.}
\email{wjyan@bnu.edu.cn}

\author[Y.~Zhou]{Yi Zhou}
\address[Y.~Zhou]{School of Mathematical Sciences, Laboratory of Mathematics and Complex Systems, Beijing Normal University, Beijing 100875, P. R. China}
\email{yizhou@bnu.edu.cn}

\thanks{This project is partially supported by the NSFC (No. 12271038, 12371048, 12371049, 12526205, 12571049), the Fundamental Research Funds for the Central Universities and the Nankai Zhide Foundation.}


\begin{abstract}
	We disprove Grove's double soul conjecture.
	For $K=E_7,E_8$ and every $r\ge 1$, neither $K^r$ nor any quotient
	$K^r/H$ by a proper closed subgroup admits a smooth double disk bundle
	decomposition. Moreover, subtorus quotients yield infinitely many simply
	connected homotopy types of counterexamples in every dimension
	$n\ge 2395$. In lower dimension, the $24$-dimensional biquotient
	$S^1\backslash\mathrm{SO}(10)/(\mathrm{SO}(5)\times\mathrm{SO}(5))$
	also admits no such decomposition. Finally, we classify all compact
	irreducible symmetric spaces admitting a smooth double disk bundle
	decomposition. All examples mentioned above admit canonical metrics
    of nonnegative sectional curvatures.
\end{abstract}
\maketitle

\section{Introduction}\label{sec:intro}

A \emph{smooth double disk bundle decomposition} of a closed smooth manifold \(M\) is a diffeomorphism
\begin{equation*}
	M\cong D_-\cup_\varphi D_+,\qquad
	L=\partial D_-\xrightarrow[\cong]{\ \varphi\ }\partial D_+,
\end{equation*}
where \(D_\pm\to B_\pm\) are smooth disk bundles of positive fiber dimensions over nonempty closed smooth manifolds \(B_\pm\) (with arbitrary structure group \(\operatorname{Diff}(D^k)\) and possibly disconnected bases) and \(\varphi\) is an arbitrary diffeomorphism of their sphere-bundle boundaries. No invariance, linearity, or metric compatibility is assumed.

Inspired by the soul theorem of Cheeger and Gromoll \cite{CG} for complete noncompact manifolds of nonnegative sectional curvature, and motivated by Bott's rational ellipticity conjecture via collapsing to an interval \cite{GH}, Grove \cite[\S5]{Grove} proposed the \emph{double soul conjecture}: every closed simply connected manifold admitting a Riemannian metric of nonnegative sectional curvature admits a smooth double disk bundle decomposition. Without simple connectivity, Grove already noted the Poincar\'e homology sphere \(S^3/I^*\), and DeVito \cite{DeVito} constructed infinitely many positively curved \(3\)-dimensional and flat counterexamples.

Until recently, every known closed simply connected manifold of positive sectional curvature and every compact simply connected simple Lie group other than \(E_7\) and \(E_8\) was shown to admit a double disk bundle decomposition \cite{DGK}. For \(E_7\) and \(E_8\), Kollross \cite[Theorem~18]{Kollross} ruled out isometric cohomogeneity-one actions in their bi-invariant metrics, leaving the topological existence of a double disk bundle decomposition open \cite[\S3]{DGK}. Notice that rational homotopy theory cannot detect an obstruction here: both \(E_7\) and \(E_8\) are rationally products of odd spheres \cite{FHT}, which split trivially along an equator of any factor.

In this paper, we disprove Grove's double soul conjecture and its almost nonnegative curvature variant in the smooth category, determine the abundance and low-dimensional onset of simply connected counterexamples, and completely classify compact irreducible symmetric spaces with respect to double disk bundle decompositions and isoparametric geometry.

%\subsection*{Main results}
Our first theorem rules out double disk bundle decompositions on all positive finite Cartesian powers of \(E_7\) and \(E_8\). The main result of this paper is the following

\begin{theorem}\label{thm:main}
	Let \(K\) be the compact simply connected Lie group \(E_7\) or \(E_8\). For every integer \(r\ge 1\), the manifold \(K^r\) admits no smooth double disk bundle decomposition.
\end{theorem}

Since bi-invariant metrics on \(K^r\) have nonnegative sectional curvature, \autoref{thm:main} yields closed simply connected counterexamples to Grove's double soul conjecture in every dimension \(133r\) and \(248r\) (\(r\ge 1\)). Because smooth double disk bundle decompositions lift along smooth fiber bundles (\autoref{lem:ddbd-lift}), the obstruction descends to every quotient \(K^r/H\) by a proper closed subgroup \(H\subset K^r\), each carrying a normal homogeneous metric of nonnegative sectional curvature. Varying subtori \(S\subset K^r\) and detecting the cup-product kernel in \(H^4(K^r/S;\Z)\) via a positive-semidefinite cone argument yields an abundance of counterexamples in fixed dimensions, answering in a strong form the homogeneous-space question of DeVito \cite[Question~1.3]{DeVito}.

\begin{theorem}\label{thm:subtorus}
	Let \(K=E_7\) or \(E_8\) and let \(r\ge 1\). For every proper closed subgroup \(H\subset K^r\), the homogeneous manifold \(K^r/H\) admits no smooth double disk bundle decomposition. Moreover, for every integer \(n\ge 2395\) (as well as every \(n\in[127,132]\cup[241,247]\)), there exist infinitely many closed, simply connected, normal homogeneous \(n\)-manifolds of pairwise distinct homotopy types realized as subtorus quotients of finite Cartesian
powers of \(E_7\) or \(E_8\) that admit no smooth double disk bundle decomposition.
\end{theorem}

As noted in \autoref{sec:subtorus}, allowing products with quotients by proper connected semisimple subgroups lowers the threshold below \(2395\) and produces infinite families starting as low as dimension \(182\).

A natural question immediately arises: \emph{what is the lowest dimension of a closed simply connected counterexample to Grove's double soul conjecture?} In low dimensions, the conjecture exhibits striking rigidity. Ge and Tang \cite{GT} proved that any smooth homotopy \(4\)-sphere admitting a properly transnormal function and hence any linear double disk bundle decompositions is diffeomorphic to the standard \(S^4\). More generally, Ge and Radeschi \cite{GR} showed that every closed simply connected \(4\)-manifold admitting a codimension-one singular Riemannian foliation (equivalently, a linear double disk bundle decomposition) is diffeomorphic to one of the five standard manifolds \(S^4\), \(\mathbb{CP}^2\), \(S^2\times S^2\), or \(\mathbb{CP}^2\#\pm\mathbb{CP}^2\), which are precisely the known closed simply connected \(4\)-manifolds of nonnegative sectional curvature. Together with the positive results under torus symmetry in dimensions \(4,5,6\) \cite{GW,DGK}, the double soul conjecture remains plausible in dimension \(4\) (and open in dimensions \(4\) through \(23\)).

While the smallest counterexample among irreducible symmetric spaces is the \(42\)-dimensional space \(\mathrm{EI}=E_6/\operatorname{PSp}(4)\) (\autoref{thm:classification} below), searching beyond homogeneous spaces to equal-rank biquotients substantially lowers the dimension. Let \(S^1\) act on \(\R^{10}=\mathbb{C}^5\) by complex scalar multiplication, and embed \(\SO(5)\times\SO(5)\) block diagonally in \(\SO(10)\).

\begin{theorem}\label{thm:24dim}
	The closed simply connected \(24\)-manifold
	\begin{equation*}
		X=S^1\backslash\SO(10)/(\SO(5)\times\SO(5))
	\end{equation*}
	admits a Riemannian metric of nonnegative sectional curvature and admits no smooth double disk bundle decomposition.
\end{theorem}

On any closed simply connected manifold, a Morse--Bott function with only two critical values, a nonconstant smooth transnormal function (\(\|\nabla f\|^2=b(f)\)), or a singular Riemannian foliation of codimension one induces a double disk bundle decomposition. Conversely, Qian and Tang \cite[Theorem~1.1]{QT} showed that any such decomposition with connected bases of codimension at least two is realized by an isoparametric function for a suitable metric. Combined with Wang's structure theorem \cite{Wang} and \autoref{lem:geom-splitting}, \autoref{thm:main}, \autoref{thm:subtorus}, and \autoref{thm:24dim} yield immediate obstructions to critical-level and foliation geometry.

\begin{corollary}\label{cor:levels}
	Let \(M\) be the \(24\)-manifold \(X\) of \autoref{thm:24dim} or any quotient \(K^r/H\) as in \autoref{thm:subtorus}. Then every nonconstant Morse--Bott function on \(M\) has at least three critical values, and no Riemannian metric on \(M\) admits a nonconstant smooth transnormal function (in particular, no nonconstant isoparametric function) or a singular Riemannian foliation of codimension one.
\end{corollary}

\begin{proof}
	By \autoref{lem:ddbd-lift} we may pass to the universal cover (which is \(X\) or \(K^r/H^0\), where \(H^0\) is the identity component of \(H\)). A Morse--Bott function with two critical values yields a double disk bundle decomposition by \cite[Proposition~2.2]{QT} and \cite[Proposition~4.1]{DGK}, while a nonconstant smooth transnormal function or a codimension-one singular Riemannian foliation does so by \autoref{lem:geom-splitting}, contradicting \autoref{thm:subtorus} or \autoref{thm:24dim}.
\end{proof}

Finally, combining \autoref{thm:main} with an intrinsic obstruction for \(\mathrm{EI}=E_6/\operatorname{PSp}(4)\), Kollross's classification of cohomogeneity-one actions \cite{KollrossClass}, and the isoparametric foliation theory of Heintze, Liu, and Olmos \cite{HLO}, we obtain a complete topological and geometric classification for compact irreducible symmetric spaces.

\begin{theorem}\label{thm:classification}
	Let \(M\) be a connected compact Riemannian symmetric space of dimension at least two with irreducible universal Riemannian covering space \(\widetilde{M}\). The following conditions are equivalent:
	\begin{enumerate}[label=\textup{(\roman*)}]
		\item \(M\) admits a smooth double disk bundle decomposition.
		\item \(M\) admits an isometric action of cohomogeneity one by a compact Lie group.
		\item \(M\) admits a compact immersed isoparametric hypersurface without boundary.
		\item \(M\) admits an isoparametric function.
		\item \(M\) admits a transnormal function for some Riemannian metric.
		\item \(M\) admits a singular Riemannian foliation of codimension one for some Riemannian metric.
	\end{enumerate}
	In \textup{(ii)}--\textup{(iv)} the metric is the given symmetric metric. These conditions hold if and only if, up to isometry and rescaling,
	\begin{equation*}
		\widetilde{M}\notin\{\mathrm{EI},\mathrm{EV},\mathrm{EVI},
		\mathrm{EVII},\mathrm{EVIII},\mathrm{EIX},E_7,E_8\}.
	\end{equation*}
\end{theorem}

Here \(\mathrm{EI}=E_6/\operatorname{PSp}(4)\) (\(\dim 42\)), \(\mathrm{EV}=E_7/(\mathrm{SU}(8)/\{\pm I_8\})\) (\(\dim 70\)), \(\mathrm{EVI}=E_7/(\mathrm{Spin}(12)\cdot\mathrm{Sp}(1))\) (\(\dim 64\)), \(\mathrm{EVII}=E_7/(E_6\cdot\mathrm{U}(1))\) (\(\dim 54\)), \(\mathrm{EVIII}=E_8/\mathrm{Ss}(16)\) (\(\dim 128\)), and \(\mathrm{EIX}=E_8/(E_7\cdot\mathrm{Sp}(1))\) (\(\dim 112\)), where \(\mathrm{Ss}(16)\) denotes the semispin group \cite{Yokota}. Since \(\mathrm{EV}\)--\(\mathrm{EIX}\) are quotients of \(E_7\) or \(E_8\), they are ruled out directly by \autoref{thm:subtorus}; the remaining exceptional obstruction is \(\mathrm{EI}\).

\subsection*{Overview of the proofs}
All three nonexistence proofs begin from the rational classification of double mapping cylinders by Grove and Halperin \cite{GH} (in the form of \cite{DGK}), which restricts the sphere-fiber dimensions \(a,b\ge 1\) and the orientability of the two normal bundles in terms of \(\pi_*(M)\otimes\Q\). Beyond that common starting point, the geometric features of \(K^r\), \(X\), and \(\mathrm{EI}\) call for three distinct torsion-sensitive mechanisms.

\medskip\noindent
\emph{1. Loop-space rigidity and path-fibration pullback for \(K^r\) (\autoref{sec:detect}--\autoref{sec:cover}).}
On \(G=K^r\), lifting the two disk halves to the contractible based path space \(PG\) produces spaces \(F_\pm\) whose integral homology is concentrated in alternating degrees
\begin{equation}\label{eq:marks}
	0,\quad b,\quad m,\quad m+b,\quad 2m,\quad\ldots\qquad (m=a+b)
\end{equation}
via the Thom shift isomorphisms, and is finitely generated over the Noetherian, torsion-free Pontryagin algebra \(H_*(\Omega G;\Z)\). Commutativity of loop concatenation at the initial endpoint with normal-disk shifts at the terminal endpoint yields a factorial identity (\autoref{lem:orbit}) showing that the rational loop-factor degree \(s\) is detected by an indivisible integral primitive \(u\in H^s(\Omega G;\Z)\) at \emph{every} prime simultaneously. Acting by based diffeomorphisms of \(K^r\) generating \(\mathrm{GL}_r(\Z)\) on the primitive lattice concentrates \(u\) into the first coordinate across all primes (\autoref{lem:coordinate}); Steenrod reduced powers \(\mathcal{P}^1\) at \(p=5,7,11\) then force the maximal exponent \(s=34\) for \(E_7\) and \(s=58\) for \(E_8\) (\autoref{prop:degree}).

To descend from \(K^r\) to a single factor without requiring any transverse intersection of the zero sections, we pull the decomposition back along the fibration \(E=K\times P_e(K^{r-1})\to K^r\). This preserves the finite-rank normal bundles, the finite-type property of the bases, and the homotopy fibers \(F_\pm\), while replacing the ambient space by \(E\simeq K\). Alternating Thom mapping cones at the cochain level and applying the Eilenberg--Moore comparison translates the nonzero orbit into a nontrivial bar class in \(\Tor^A_{2,s+2}(\F_p,\F_p)\) (\autoref{lem:cuts}), restricting how defining relations in \(A=H^*(K;\F_p)\) split into factors. For \(E_8\), the truncations \(y_{12}^5=0\) over \(\F_5\) and \(y_{20}^3=0\) over \(\F_3\) impose immediate incompatible rank conditions. For \(E_7\), the relation \(x_9^4=0\) over \(\F_2\) permits the symmetric splitting \(x_9^2\mid x_9^2\), so we deduce \(j_-^*(x_9^2)=0\) in all remaining cases (\autoref{lem:restriction}) and pull back to the \(3\)-connected cover \(\widetilde{E}\simeq E_7\langle 3\rangle\). There, naturality of transgression produces \(w\in H^{17}(X;\F_2)\) with \(\Sq^2 w\) restricting from \(y_{19}\); an Adem relation forces \(\Sq^8\Sq^2 w=0\), contradicting the injectivity of restriction on \(y_{27}\).

\medskip\noindent
%\emph{2. Compact principal-bundle pullback and Borel transgression for the \(24\)-manifold \(X\) (\autoref{sec:24dim}).}
%For \(X=S^1\backslash\SO(10)/(\SO(5)\times\SO(5))\), the Euler characteristic \(\chi(X)=30\ne 0\) immediately excludes all even-even fiber pairs, and \(H^*(X;\F_2)\) is a complete intersection \(\F_2[x,a,b,c,d]/(f_6,\ldots,f_{10})\). Pulling a hypothetical decomposition back along the principal \((S^1\times\SO(5))\)-bundle \(V=V_5(\R^{10})\to X\) kills both section duals while keeping \(V\) compact (preserving Poincar\'e duality on \(V\)) and yielding an exterior algebra \(H^*(V;\F_2)=\Lambda(v_5,\ldots,v_9)\). Residue-class counting on the lifted Thom sequences pins down the minimal nonzero Gysin degree \(m\), and comparing the Borel Serre spectral sequences of \(\widetilde{B}_-\) and \(V\) over \(B(S^1\times\SO(5))\) converts the vanishing of a lifted Gysin class on \(\widetilde{B}_-\) into elementary ideal non-membership contradictions in \(\F_2[x,a,b,c,d]\) including the nonorientable case \((1,3)\).
\emph{2. Principal-bundle pullback and the first nonzero Gysin degree for the \(24\)-manifold \(X\) (\autoref{sec:24dim}).}
For \(X=S^1\backslash\SO(10)/(\SO(5)\times\SO(5))\), pulling a hypothetical decomposition back along the principal \((S^1\times\SO(5))\)-bundle \(V=V_5(\R^{10})\to X\) kills both section duals (\autoref{lem:24-ss}), so the two lifted Gysin maps have a common image \(I\subset H^*(V;\F_2)\).
Passing to the quotients of \(H^*(\widetilde B_\pm;\F_2)\) by the ideals generated by positive-degree classes from \(V\), we use the \(4\)-connectivity of \(V\) and the two Thom sequences to show that \(I\) vanishes in the four degrees immediately following its first nonzero degree.
Poincar\'e duality and the Steenrod squares \(\Sq^1,\Sq^2\) then restrict the first nonzero Gysin degree to \(8\) or \(9\) (\autoref{lem:24-degree}).
In the orientable cases we show that both section duals on \(X\) are nonzero and use Thom's identity and low-degree cup products to contradict the disjointness of the sections.
For the nonorientable pair \((1,3)\), we construct a class in \(H^5(B_+;\F_2)\) whose pullback maps to \(1\) under three successive Thom connecting maps, contradicting the vanishing of its image in the quotient.

\medskip\noindent
\emph{3. Jordan-block pairings and mod-\(2\) commutators for \(\mathrm{EI}\) (\autoref{sec:ei}--\autoref{sec:classification}).}
For \(\mathrm{EI}=E_6/\operatorname{PSp}(4)\), composing the two Thom connecting maps defines a negative-degree endomorphism \(E=d_Cd_A\) whose Jordan blocks enforce a degree pairing on \(H^*(\mathrm{EI};k)\) (\autoref{lem:ei-two-thom}), eliminating most rank pairs over \(\Q\) and \(\F_2\). On the remaining diagonal pairs \((2,2)\) and \((4,4)\), fiberwise antipodal maps act on the rational lines of the homotopy fiber \(F\) to force an even Euler integral. Using the antidiagonal section of \(L\times_C L\) over \(\F_2\) (which requires no orientability), we construct an invertible commutator relation for \(E\) and apply Feinberg's trace criterion (\autoref{lem:ei-trace}) to force all Jordan block lengths to be divisible by \(16/(r+s)\), yielding a single uniform Betti-number contradiction. The six-way classification in \autoref{thm:classification} then follows by combining \autoref{thm:subtorus}, the \(\mathrm{EI}\) obstruction, Lytchak's polarity theorem for codimension-one foliations, the global isoparametric foliation theorem of Heintze, Liu, and Olmos \cite{HLO}, and the descent of Kollross's cohomogeneity-one actions to arbitrary symmetric quotients.

\begin{remark}\label{rem:topological}
The nonexistence results in Theorems~\ref{thm:main}--\ref{thm:24dim}
and \autoref{prop:ei} hold even for topological disk bundles
over closed topological manifolds with arbitrary boundary
homeomorphisms as gluing maps.
Consequently, \autoref{thm:classification} remains valid with
\emph{topological} in place of \emph{smooth} in \textup{(i)}.

Indeed, the Alexander trick and the bundle homotopy theorem
identify each disk bundle with the fiberwise cone on its boundary.
For simply connected \(M\), one may assume the bases connected
by absorbing product cylinders as in the proof of
\cite[Proposition~4.1]{DGK}.
The conclusion of \cite[Proposition~4.2]{DGK} then follows
from the mod~\(2\) Thom isomorphism and the vanishing of
\(H^1(M,D_\pm;\F_2)\).
The double mapping cylinder results of \cite{GH,DGK} therefore
apply, and the Thom and Gysin maps and Stiefel--Whitney classes
are defined via relative Thom classes.
The bundle homotopy theorem also replaces parallel transport
in \autoref{lem:ddbd-lift}.

In \autoref{sec:ei}, the antipodal constructions can be recovered
cohomologically from the diagonal section \(\Delta\) of
\(\pi_1\colon L\times_C L\to L\).
The Gysin sequence uniquely determines \(\omega\) in
\autoref{lem:ei-commutator} by
\(\pi_{1!}\omega=1\) and \(\Delta^*\omega=0\).
For oriented even-dimensional sphere bundles, the same
normalization over \(\Z\) gives \(e_q=-\pi_{1!}(\omega^2)\)
and the reflection \(z\mapsto z-e_q\,q^*q_!z\)
in \autoref{lem:ei-antipodal}, and similarly for \(p\).
\end{remark}

\subsection*{Organization and notation}
\autoref{sec:detect} develops the loop-space orbit detection, \(\mathrm{GL}_r(\Z)\) coordinate concentration, and path-fibration pullback for \(K^r\). \autoref{sec:relation} proves the Eilenberg--Moore bar-relation criterion and completes the proof of \autoref{thm:main} for \((E_8)^r\). \autoref{sec:seven} and \autoref{sec:cover} establish the mod-\(2\) restriction \(j_-^*(x_9^2)=0\) and finish \autoref{thm:main} for \((E_7)^r\) via the \(3\)-connected cover. \autoref{sec:subtorus} proves the lifting lemma and \autoref{thm:subtorus}. \autoref{sec:24dim} proves \autoref{thm:24dim} for the \(24\)-manifold \(X\). \autoref{sec:ei} rules out double disk bundle decompositions on \(\mathrm{EI}\), and \autoref{sec:classification} completes the proof of \autoref{thm:classification}.

Throughout \autoref{sec:detect}--\autoref{sec:cover}, for a smooth double disk bundle decomposition with connected bases \(B_\pm\) of positive normal ranks, we write
\begin{equation*}
	a=a_-=\operatorname{rank}\xi_- -1,\qquad
	b=a_+=\operatorname{rank}\xi_+ -1,\qquad m=a+b,
\end{equation*}
where \(\xi_\pm\) are the normal bundles of smooth interior sections \(j_\pm\colon B_\pm\hookrightarrow G\). For any pair of oriented finite-rank disk bundles \(D_\pm\to B_\pm\) covering a space \(E\) along a common boundary \(L\), the two Thom sequences take the form
\begin{equation}\label{eq:thom}
	H^{d-a_i-1}(B_i)\xrightarrow{J_i} H^d(E)
	\xrightarrow{j_{-i}^*} H^d(B_{-i})\xrightarrow{\partial_i}
	H^{d-a_i}(B_i)\xrightarrow{J_i} H^{d+1}(E),
\end{equation}
where \(J_i=(j_i)_!\) is the Thom pushforward, \(P_i=J_i 1\), and \(\partial_i\) restricts to \(L\) and integrates along the \(S^{a_i}\) fibers over \(B_i\). We use the projection formula for both maps, with the usual graded signs.

\section{A degree detected at every prime and reduction to one factor}\label{sec:detect}

Suppose \(G=K^r\) (\(K=E_7\) or \(E_8\), \(r\ge 1\)) has a decomposition as in \autoref{sec:intro}. Then \(a,b>0\), since a rank-one bundle would induce a nontrivial double cover \cite[Proposition~3.2]{DeVito}. For nonlinear disk bundles take smooth interior sections (the open fibers are contractible) and their normal bundles \(\xi_i\). In each punctured fiber both the boundary and a small normal sphere include by homotopy equivalences. The same holds on total spaces, so excision identifies the Thom maps with those of \(\xi_i\), also after pullback along a fibration.

The space \(F\) is the homotopy fiber of \(L\hookrightarrow G\). By Grove and Halperin \cite[Theorems~1.3, 1.8]{GH} in the form of \cite[Table~1, Theorems~4.4, 4.11]{DGK},
\begin{equation*}
	H^*(F;\Q)/\sqrt{0}\cong\Q[z_s],\qquad \pi_{s+1}(G)\otimes\Q\ne0.
\end{equation*}
Here \(s\) is the even rational homotopy degree of the loop factor \(\Omega S^k\), equal to \(k-1\) for odd \(k\) and \(2(k-1)\) otherwise. Thus \(s\) is twice an exponent of \(K\) \cite[Theorem~5.7]{KOT} (each occurring with multiplicity \(r\) in \(G=K^r\)), from the list
\begin{equation}\label{eq:degrees}
	\begin{array}{c|l}
		E_7 & 2,10,14,18,22,26,34\\
		E_8 & 2,14,22,26,34,38,46,58.
	\end{array}
\end{equation}
The nonorientable and exceptional rows require \(4\mid s\) or \(s=6\). Hence both bundles are orientable and the remaining rows yield
\begin{equation}\label{eq:patterns}
	a=b=s,\qquad m=s,\qquad\text{or}\qquad 2m=s\quad(m\text{ odd}).
\end{equation}

\begin{lemma}\label{lem:orbit}
	There is an indivisible integral primitive \(u\in H^s(\Omega G;\Z)\) such that at each prime \(p\), the degree-\(s\) images of \(e_i^*\colon H^s(F_i;\F_p)\to H^s(\Omega G;\F_p)\) are zero or \(\F_p\bar u\). At least one is nonzero, and both are if \(m\mid s\). For any \(v\in H_s(\Omega G;\Z)\) with \(\langle u,v\rangle=1\), at odd primes every nonzero class in degree \(js\) (\(j\ge 1\)) of an orbit image detecting \(\bar u\) pairs nontrivially with \(v^j\).
\end{lemma}

\begin{proof}
	Put \(H=H_*(\Omega G;\Z)\) and \(M=H_*(F_-;\Z)\oplus H_*(F_+;\Z)\). By \cite{Bott}, \cite[Theorem~21.7]{Milnor}, \cite[Corollary~5.2]{LM}, \(H\cong H_*(\Omega K;\Z)^{\otimes r}\) is free over \(\Z\), even, and finitely generated as an algebra. It is commutative since \(G\) is a group, hence Noetherian. Filtering the endpoint fibrations over the cells of the compact manifolds \(D_\pm\) proves that \(M\) is finite over \(H\): each cell contributes a shifted copy of the regular module by equivariant trivialization up to homotopy.

	In the contractible based path space \(PG\), excision and the Thom isomorphism imply, for \(q\ge0\),
	\begin{equation}\label{eq:shift}
		S\colon H_q(F_i;\Z)\xrightarrow{\ \cong\ }H_{q+a_i+1}(PG,F_{-i};\Z)
		\xrightarrow[\cong]{\ \partial\ }H_{q+a_i}(F_{-i};\Z).
	\end{equation}
	Indeed, radial contraction identifies the excised pair up to homotopy with the disk and sphere bundles over the homotopy fiber of \(j_i\). Also \(H_j(F_{-i};\Z)=0\) for \(0<j<a_i\). Since \(F_i\) is connected, the shifts \(S^\ell1_i\) of the two units form an integral basis, proving \eqref{eq:marks}.

	Loop concatenation pulls the Thom class back to its external product with \(1\). The cap product and boundary formulas give \(S\rho(h)=\rho(h)S\) for the action \(\rho\), since \(H\) is even. Thus \(\rho(h)\) is determined by \(\rho(h)1_i=e_{i*}h\). Over any field the positive-degree action cannot vanish, by finite generation and \eqref{eq:marks}.

	Both orbits factor through \(e\colon\Omega G\to F\). Rationally \(e^*\) kills nilpotents since \(H^*(\Omega G;\Q)\) is polynomial \cite{MM,FHT}. It cannot kill \(z_s\) as well. Scale \(e^*z_s\) to an indivisible integral class \(u\in H^s(\Omega G;\Z)\). Both rational images lie in \(\Q[u]\), and at least one contains \(u\) by Mayer--Vietoris for \(PG=F_-\cup_F F_+\). As the action vanishes in lower positive degrees, \(u\) annihilates all products of positive-degree classes in \(H\), hence is primitive.

	Let \(v\in H_s(\Omega G;\Z)\) satisfy \(\langle u,v\rangle=1\), and put \(D=\rho(v)\). Primitivity gives \(\langle u^j,v^j\rangle=j!\). Both degree-\(js\) orbit images lie in \(\Q u^j\) rationally. Comparing \(h\) and \(v^j\) on the two units and commuting past \(S\) therefore implies, by freeness,
	\begin{equation}\label{eq:factorial}
		j!\,\rho(h)=\langle u^j,h\rangle D^j,\qquad h\in H_{js},\quad j\ge1.
	\end{equation}
	In other positive degrees the action is zero. Freeness gives integral lifts of mod \(p\) homology classes. If \(D\) vanished modulo \(p\), then \(p^j\mid D^j\) and \(v_p(j!)<j\) would kill the entire positive-degree action modulo \(p\). Thus \eqref{eq:factorial} for \(j=1\) determines the asserted line \(\F_p\bar u\).

	By \eqref{eq:patterns} and \eqref{eq:shift}, \(D1_i=\lambda_i S^k1_{\tau(i)}\), with \(k=1,2,4\), respectively, and \(\tau\) exchanging signs only for \(k=1\). For even \(k\), \(D^j1_i=\lambda_i^j S^{kj}1_i\). If \(p\mid\lambda_i\), the same divisibility argument makes the infinite span of the \(S^\ell1_i\) a trivial submodule modulo \(p\), contradicting Noetherianity.

	For odd \(p\) and \(e_i^*\alpha=\bar u\), we have \(\langle\alpha^2,D^21_i\rangle=\langle\bar u^2,v^2\rangle=2\ne0\) modulo \(p\). The shift formula implies \(D^j1_i\ne0\) for all \(j\), even when \(\tau\) exchanges signs. By \eqref{eq:marks} each nonzero class in the degree-\(js\) image of \(e_i^*\) therefore pairs nontrivially with \(v^j\).
\end{proof}

\begin{lemma}\label{lem:coordinate}
	After pulling back the decomposition along a based diffeomorphism of \(G=K^r\), we may assume that
	\begin{equation}\label{eq:active}
		u=(\Omega\pr_1)^*u_0,
	\end{equation}
	where \(u_0\) generates the rank-one primitive lattice of \(H^s(\Omega K;\Z)\).
\end{lemma}

\begin{proof}
	Over \(\Q\), the polynomial Hopf algebra \(H^*(\Omega K;\Q)\) is freely generated by the suspensions of the exterior generators of \(K\), so its primitive space in degree \(s\) is one-dimensional. Since \(H^*(\Omega K;\Z)\) is torsion-free, the integral kernel of the reduced coproduct in degree \(s\) is a saturated rank-one lattice, generated by a class \(u_0\).

	On the product \(G=K^r\), mixed K\"unneth summands in \(H_s(\Omega G;\Z)\) are products of positive-degree classes and are annihilated by the primitive \(u\). Restricting to each coordinate therefore gives
	\begin{equation*}
		u=\sum_{\nu=1}^r n_\nu (\Omega\pr_\nu)^* u_0,\qquad \gcd(n_1,\ldots,n_r)=1,
	\end{equation*}
	the greatest common divisor being \(1\) by indivisibility of \(u\).

	Coordinate permutations, inversion in a coordinate, and the shear maps
	\begin{equation*}
		(g_i,g_j)\longmapsto (g_ig_j,g_j)\qquad (i\ne j)
	\end{equation*}
	fixing the remaining coordinates are based diffeomorphisms of \(K^r\). On loop spaces, pointwise multiplication is homotopic to concatenation by reparametrizing the two loops onto successive halves of the unit interval. On the primitive lattice \(\Z^r\cong\bigoplus_{\nu=1}^r \Z(\Omega\pr_\nu)^*u_0\), these diffeomorphisms induce permutations, sign changes, and elementary additions, which generate \(\mathrm{GL}_r(\Z)\). Pulling back the decomposition along a suitable composite carries \(u\) to \((\Omega\pr_1)^*u_0\) by naturality of the orbit maps.
\end{proof}

Write \(\iota_1\colon K\to G\) for the inclusion of the first coordinate factor, and set \(e_i'=e_i\circ\Omega\iota_1\colon\Omega K\to F_i\).

\begin{proposition}\label{prop:degree}
	\(s=34\) for \(K=E_7\) and \(s=58\) for \(K=E_8\).
\end{proposition}

\begin{proof}
	Assume \eqref{eq:active}. Choose \(v_0\in H_s(\Omega K;\Z)\) with \(\langle u_0,v_0\rangle=1\), and set \(v=(\Omega\iota_1)_*v_0\in H_s(\Omega G;\Z)\), so \(\langle u,v\rangle=1\). By \autoref{lem:orbit}, at each prime \(p\) at least one of the restricted orbit maps \((e_i')^*\colon H^s(F_i;\F_p)\to H^s(\Omega K;\F_p)\) has image \(\F_p\bar u_0\) (and both do if \(m\mid s\)). At odd primes, if \((e_i')^*\) detects \(\bar u_0\), then any nonzero class \(\beta\) in degree \(js\) (\(j>1\)) of its image comes from a class in \(\operatorname{im}e_i^*\) pairing nontrivially with \(v^j=(\Omega\iota_1)_*(v_0^j)\), so \(\langle\beta,v_0^j\rangle\ne0\) and \(\beta\) is not primitive in \(H^*(\Omega K;\F_p)\).

	For each nonempty entry below, \(H^*(K;\F_p)\) is exterior on \(x_{d+1}\) for \(d\) in \eqref{eq:degrees}. The table lists values of \(d\) for which \(\mathcal P^1 x_{d+1}\) has a nonzero indecomposable term, by \cite[(9.5), (10.1), (10.2)]{MNT} and, at \(11\), the factors \(B(15,35)\), \(B(39,59)\) of \cite[Theorem~5.7]{KOT}.
	\begin{equation*}
		\begin{array}{c|ccc}
		&p=5&p=7&p=11\\ \hline
		E_7&2,14,18,26&10,22&-\\
		E_8&-&2,22,26,34,46&14,38
		\end{array}
	\end{equation*}
	The length-one classes represent the suspensions \(\sigma x_{d+1}\) and survive since the Eilenberg--Moore spectral sequence is even in total degree from \(E_2\) onwards. Equality of rational and mod \(p\) Betti numbers gives \(p\)-local lifts. In degree \(s\) the suspended lift and \(u_0\) span the same rational primitive line \cite{MM} and differ by a \(p\)-local unit since both reduce nontrivially.

	If \(s\) occurred in the table, \((e_i')^*\) would contain \(\sigma x_{s+1}\) in its image. Suspension kills products and commutes with \(\mathcal P^1\), giving a higher nonzero primitive in that image, a contradiction. Only the largest degree in each row of \eqref{eq:degrees} remains.
\end{proof}

\subsection*{Pullback to a single factor}
Let \(J=K^{r-1}\) (a point if \(r=1\)) and let \(P_eJ\) be the space of paths \(\gamma\colon[0,1]\to J\) with \(\gamma(0)=e\). Consider the fibration
\begin{equation*}
	E=K\times P_eJ,\qquad q\colon E\longrightarrow G=K\times J,\qquad q(g,\gamma)=(g,\gamma(1)).
\end{equation*}
The inclusion of constant paths induces a homotopy equivalence \(K\xrightarrow{\simeq} E\) over \(\iota_1\). Set \(D_i'=q^{-1}(D_i)\), \(B_i'=q^{-1}(B_i)\), \(L'=q^{-1}(L)\), and \(j_i'\colon B_i'\hookrightarrow E\).

Writing the inclusion of a half as \(d_i(v)=(g_i(v),k_i(v))\) for \(v\in D(\xi_i)_b\), the map sending \((b,\gamma,v)\) with \(\gamma(1)=k_i(0_b)\) to
\begin{equation*}
	\bigl(g_i(v),\; t\longmapsto k_i(tv)k_i(0_b)^{-1}\gamma(t)\bigr)
\end{equation*}
is a homeomorphism identifying \(D_i'\) with the disk bundle of the pullback \(\xi_i'\) over \(B_i'\), respecting the sphere bundles and zero sections. (For nonlinear smooth disk bundles, the same homotopy equivalence of punctured fibers holds after pullback along \(q\).) Because \(B_i, L\) are compact manifolds and the fiber \(\Omega J\) of \(q\) has CW homotopy type and finite-type homology \cite{Bott}, the Serre spectral sequence shows that \(E, B_i', L'\) are simply connected or connected spaces of CW homotopy type and finite type.

By homotopy pullback, the homotopy fibers of \(D_i'\to E\) are still \(F_i\), and the induced orbit map \(\Omega E\simeq\Omega K\to F_i\) is \(e_i'=e_i\circ\Omega\iota_1\). In particular, at every prime \(p\), at least one of \((e_i')^*\) is nonzero in degree \(s\), and both are nonzero if \(m\mid s\).

From \autoref{sec:relation} onward, we suppress the primes and work on the ambient space \(E\simeq K\) with the pulled-back disk bundles \(D_\pm\to B_\pm\) and inclusions \(j_\pm\colon B_\pm\hookrightarrow E\). No compactness or Poincar\'e duality on \(B_\pm\) will be used.

\section{From the orbit to a relation}\label{sec:relation}

Write \(k=\F_p\) and \(A=H^*(E;k)\cong H^*(K;k)\). Choose the signs so that \((e_-')^*\) is nonzero in degree \(s\). Either choice works if \(m\mid s\) by \autoref{lem:orbit} and \eqref{eq:active}. We index \(\Tor\) by bar length and internal degree.

\begin{lemma}\label{lem:cuts}
	Suppose \(A\) has no indecomposable in degree \(s+1\). If \(2m=s\), assume also \(P_-=0\). Then the orbit produces a nonzero class
	\begin{equation}\label{eq:bar-class}
		\left[\sum_{q\in I}\pm(W_q\mid Z_q)\right]\in\Tor^A_{2,s+2}(k,k),
		\qquad |W_q|=q+1,\quad |Z_q|=s-q+1.
	\end{equation}
	The entries are as follows, with stars denoting unspecified classes.
	\begin{equation*}
		\begin{array}{c|c|c|c}
		& I & (W_b,Z_b)&(W_m,Z_m)\\ \hline
		a=b=s & \varnothing & - & -\\
		m=s & \{b\} & (P_+,P_-) & -\\
		2m=s & \{b,m\} & (P_+,*) & (V,*),\quad j_-^*V=0
		\end{array}
	\end{equation*}
	In particular \(a=b=s\) is impossible.
\end{lemma}

\begin{proof}
	Use right modules \(M_i=C^*(D_i;k)\) over the normalized cochains \(C=C^*(E;k)\). Since \(H^1(E;k)=0\), we may replace \(C\) by its quasi-isomorphic subalgebra consisting of constants, a complement to coboundaries in degree two and all higher cochains. With \(\Sigma\) raising degree, the pair sequence \eqref{eq:thom} comes from the exact triangle
	\begin{equation*}
		\Sigma^{a_i+1}M_i\xrightarrow{J_i}C\longrightarrow M_{-i}\longrightarrow\Sigma^{a_i}M_i.
	\end{equation*}
	Indeed left cup product with a relative Thom cocycle and excision give right module quasi-isomorphisms
	\begin{equation*}
		\Sigma^{a_i+1}M_i\longrightarrow C^*(D_i,L;k)\longleftarrow C^*(E,D_{-i};k).
	\end{equation*}

	Start with the bar resolution \(B(M_i,C,C)\), semifree by length after splitting the internal complexes over \(k\). Its free generators are adjoined in stages with differentials in earlier stages. Induction on these stages allows us to lift maps across quasi-isomorphisms up to homotopy. Taking the cone of a representative of \(J_i\) resolves \(M_{-i}\), adding a new unit \(u_0\) and shifting previous generators up by \(a_i\). The only new differential components land in \(u_0C\). The coefficient from the previous unit represents \(\pm P_i\).

	Alternate cones until the original generators, all of nonnegative degree, lie above \(s+1\), ending on the minus side. Through degree \(s\) there is one generator \(u_q\) per degree in \eqref{eq:marks}. Consecutive differential coefficients represent alternately \(P_+,P_-\) up to sign. Subtracting the preceding generator times a signed primitive erases an exact consecutive coefficient without changing the others between consecutive degrees. When \(2m=s\) this removes \(u_b\) from \(du_m\) and \(u_{m+b}\) from \(du_{2m}\). Thus
	\begin{equation}\label{eq:short-differential}
		du_s=u_0\eta+\sum_{q\in I}u_qz_q,\qquad du_q=u_0w_q\quad(q\in I),\qquad du_0=0.
	\end{equation}
	By \(d^2=0\), the \(w_q,z_q\) are cocycles representing \(W_q,Z_q\), and \(d\eta=\sum_{q\in I}\pm w_qz_q\). In the case \(2m=s\), \(V=[w_m]\) restricts to zero since the inclusion of \(u_0C\) models restriction to \(D_-\) and \(u_0w_m=du_m\).

	By naturality of the Eilenberg--Moore comparison \cite[(2.12), Example~2.6]{NS}, \cite[Theorem~4.1]{Franz}, the basepoint inclusion in \(D_-\) induces \((e_-')^*\) via evaluation
	\begin{equation*}
		M_-\otimes_C^{\mathbf L}k\longrightarrow k\otimes_C^{\mathbf L}k.
	\end{equation*}
	Indeed, the homotopy pullbacks \(D_-\times_E^h *\) and \(*\times_E^h *\) give \(F_-\) and \(\Omega E\simeq\Omega K\) after reversing paths. The base \(E\) is simply connected and the spaces \(E, D_-\) have finite type.

	Tensoring our resolution with \(k\) kills the positive-degree coefficients, so \(u_s\) generates on the left in degree \(s\). On the right lift evaluation to \(B(k,C,C)\), sending \(u_0\) to the empty bar. Recursively apply the bar contraction to the image of each differential, an augmentation-zero cycle. The contraction appends the right coefficient as the last entry with its suspension sign. Thus \eqref{eq:short-differential} gives for \(u_s\) after tensoring
	\begin{equation*}
		\pm[\eta]+\sum_{q\in I}\pm[w_q\mid z_q].
	\end{equation*}
	The lift extends by semifreeness.

	The length filtration is finite in each degree since \(C^1=0\). Its first page is the reduced bar complex of \(A\), with differential multiplying adjacent letters. Thus the two-letter part represents \eqref{eq:bar-class} on the second page. If this class vanished, the orbit class would have filtration at most one. But \(\Tor^A_{1,s+1}(k,k)=(A^+/(A^+)^2)^{s+1}=0\), and length zero contributes only in degree zero. This contradicts our choice of side without assuming collapse.
\end{proof}

\subsection*{The three rings}
With subscripts indicating degrees, Duan and Zhao \cite[Theorem~1 and Corollary~4.2]{DZ} show
\begin{align*}
	H^*(E_8;\F_5)&=\F_5[y_{12}]/(y_{12}^5)
	\otimes\Lambda(x_3,x_{11},x_{15},x_{23},x_{27},x_{35},x_{39},x_{47}),\\
	H^*(E_8;\F_3)&=\F_3[y_8,y_{20}]/(y_8^3,y_{20}^3)
	\otimes\Lambda(x_3,x_7,x_{15},x_{19},x_{27},x_{35},x_{39},x_{47}).
\end{align*}
For \(E_7\) write \(x_i=\alpha_i\). Then
\begin{equation}\label{eq:ring7}
	H^*(E_7;\F_2)=
	\F_2[x_3,x_5,x_9]/(x_3^4,x_5^4,x_9^4)
	\otimes\Lambda(x_{15},x_{17},x_{23},x_{27}).
\end{equation}
None has a generator in degree \(s+1\). Tensor the periodic resolutions alternating multiplication by \(y,y^{h-1}\) for \(k[y]/(y^h)\). In length two, projection to one factor detects the cuts \(y^i\mid y^{h-i}\), equal up to sign modulo boundaries by moving one factor across the bar. Projecting both entries to indecomposables detects the mixed pairs of distinct generators, since every summand of a bar boundary has a decomposable entry. In internal degree \(s+2\) this gives
\begin{equation}\label{eq:cuts}
	\begin{array}{cc|c|c|c|l}
		K&p&s&\text{power relation}&\text{mixed pair}&\text{possible }q+1\\ \hline
		E_8&5&58&y_{12}^5=0&-&12,24,36,48\\
		E_8&3&58&y_{20}^3=0&-&20,40\\
		E_7&2&34&x_9^4=0&x_9,x_{27}&9,18,27
	\end{array}
\end{equation}

\subsection*{The contradiction for \texorpdfstring{\(E_8^r\)}{E8r}}
By \autoref{prop:degree} and \autoref{lem:cuts}, \(m=58\) or \(29\). For \(m=58\), \(b+1\) must occur in both disjoint lists for \(E_8\) in \eqref{eq:cuts}.

For \(m=29\) the ranks sum to \(31\). At \(5\) the positive cohomology degrees through \(29\) are
\(3,11,12,14,15,18,23,24,26,27,29\).
No two sum to \(31\), so label the sides with \(P_-=0\). Since \(m+1=30\) is absent from \eqref{eq:cuts}, only \(q=b\) contributes. Hence \(b+1=12\) or \(24\). Neither degree supports cohomology at \(3\). Taking this as the minus side at \(3\) forces the other rank to be \(20\). Neither \(12+20\) nor \(24+20\) equals \(31\). This proves \autoref{thm:main} for \(E_8^r\).

\section{A restriction in degree eighteen for \texorpdfstring{\(E_7^r\)}{E7r}}\label{sec:seven}

Take \(K=E_7\), \(a\le b\), and coefficients in \(\F_2\) throughout. Put \(U=x_9^2\) in \eqref{eq:ring7}. We have

\begin{lemma}\label{lem:restriction}
	 \(j_-^*U=0\). Either \(a=b=17\) and \(P_\pm=U\), or \(m=17\) and \(P_\pm=0\), except that \(P_+\) may also equal \(x_3^2x_5^2\) for \((a,b)=(2,15)\).
\end{lemma}

\begin{proof}
	By Cartan and \cite[(1.1), Corollary~4.2]{DZ}, the common kernel of \(\Sq^1,\Sq^2,\Sq^4\) is zero in degrees \(2\) to \(9\). On \(x_3,x_5,x_3^2,x_3x_5\) use the squares of orders \(2,1,4,1\), respectively. In degree nine \(\Sq^1\) detects \(x_9\) and kills \(x_3^3\), while \(\Sq^2x_3^3=x_3^2x_5\). Thus \(P_-=0\) if \(a\le8\) and \(b\ge9\), by orientability, the Thom identity and \(H^2(B_-)=H^4(B_-)=0\) from \eqref{eq:thom}.

	In \(A^{18}\) the kernel of \(\Sq^2\) is spanned by \(U,x_3x_5^3\), since \(x_3^3x_9,x_3x_{15}\) have independent second squares. Both \(\Sq^1\) and \(\Sq^4\) kill \(U\) but neither kills \(x_3x_5^3\).

	By \autoref{prop:degree} and \autoref{lem:cuts}, \(s=34\) and \(m=34\) or \(17\). For \(m=34\), the single tensor \(P_+\mid P_-\) in \eqref{eq:bar-class} allows only \((8,26)\) or \((17,17)\) by \eqref{eq:cuts}. The former forces \(P_-=0\), a contradiction. In the latter the cut \(U\mid U\) forces coefficient one at \(U\) in both factors. Orientability and \(H^2(B_\pm)=0\) imply \(\Sq^1P_\pm=\Sq^2P_\pm=0\), hence \(P_\pm=U\) and \(j_-^*U=0\).

	For \(m=17\), \(9\le b\le16\) and \(P_-=0\). Since \(N=b+1\) is absent from \eqref{eq:cuts}, only \(q=17\) contributes. Projection to the \(x_9\) factor now shows that the class \(V\in\ker j_-^*\) in \autoref{lem:cuts} has coefficient one at \(U\). We claim
	\begin{equation}\label{eq:kernel}
		\ker j_-^*=(P_+,V)\qquad\text{through degree }23.
	\end{equation}
	Write \(V=J_+t\) with \(t\in H^a(B_+)\) by \eqref{eq:thom}. Since \(P_+A^a\) has no \(U\) term, \(t\) is not a restriction, so \(\partial_-t=1\). For \(d\le23\), \(\partial_-\) maps \(H^{d-N}(B_+)\) into \(H^{d-18}(B_-)\), consisting of restrictions since \(d-18<b\). Subtracting \(t\) times a suitable restriction thus leaves a class in \(\ker\partial_-\), itself a restriction. Applying \(J_+\) proves \eqref{eq:kernel}.

	Orientability gives \(\Sq^1P_+=0\). Since the kernel is stable under squares, \eqref{eq:kernel} and \(A^2=A^4=0\) imply \(\Sq^2P_+=0\) for \(N+2<18\) and \(\Sq^4P_+=0\) for \(N=11\). Cartan on at most three monomials per degree leaves the nonzero possibilities
	\begin{equation*}
		(N,P_+)=(10,x_5^2),\quad (15,x_5^3+x_3^2x_9),\quad (16,x_3^2x_5^2).
	\end{equation*}
	Indeed \(\Sq^1\) excludes degrees \(12,17\), and \(\Sq^2\) eliminates the survivors in degrees \(13,14\). In degree \(11\), \(\Sq^4(x_3^2x_5)=x_5^3+x_3^2x_9\). In degree \(15\) all three monomials have the same nonzero first square, and only \(x_{15}\) has nonzero second square. Here \(\Sq^8P_+=x_5U+x_3^2x_{17}\notin P_+A^8+VA^5\) by the second monomial, contradicting \eqref{eq:kernel}.

	For \(N=10\), \(a=8\), so \(H^2(B_+)=H^4(B_+)=0\). Hence \(\Sq^1,\Sq^2,\Sq^4\) kill the Thom class \(T\) of \(\xi_+\). The Adem identities \(\Sq^6=\Sq^2\Sq^4+\Sq^5\Sq^1\) and \(\Sq^{10}=\Sq^4\Sq^6+\Sq^8\Sq^2\) yield \(Tw_{10}(\xi_+)=T^2=\Sq^{10}T=0\). Thus \(j_+^*P_+=w_{10}(\xi_+)=0\) by the Thom isomorphism, contradicting injectivity in degree ten by \eqref{eq:thom} and \(H^1(B_-)=0\).

	Now \(P_+A^6=0\), so \eqref{eq:kernel} gives \(\Sq^2V=\Sq^4V=0\). Thus \(V=U\).
\end{proof}

\section{The three-connected cover}\label{sec:cover}

Pull back the path fibration over \(K_3=K(\Z,3)\) along an integral generator \(c\colon E\to K_3\). This induces the three-connected cover \(\widetilde E\to E\), homotopy equivalent to the three-connected cover of \(E_7\). Denote the inverse images of \(B_-,B_+\) by \(X,Y\) and restriction to \(X\) by \(\rho\). Through degree \(27\), \cite[Theorem~3.1]{Choi} establishes
\begin{equation}\label{eq:cover}
	H^*(\widetilde E)=\Lambda(y_{11},y_{15},y_{19},y_{23},y_{27}),\quad
	\Sq^8y_{11}=y_{19},\quad\Sq^8y_{19}=y_{27}.
\end{equation}

\begin{lemma}\label{lem:forced}
	There exists \(w\in H^{17}(X)\) with \(\Sq^2w=\rho y_{19}\).
\end{lemma}

\begin{proof}
	The fundamental class \(t_3\) of \(K_3\) modulo two, \(t_5=\Sq^2t_3\) and \(t_9=\Sq^4t_5\) pull back to \(x_3,x_5,x_9\) by \cite[(1.1)]{DZ}. Since \(\Sq^1t_9=\Sq^5t_5=t_5^2\),
	\begin{equation}\label{eq:base}
		\Sq^2(t_9^2)=(\Sq^1t_9)^2=t_5^4=\Sq^8(t_3^4).
	\end{equation}
	After replacing \(c,cj_-\) functorially by fibrations, write \(\delta_E,\delta_-\) for the coboundaries of \((E,\widetilde E)\) and \((B_-,X)\). With \(\mathrm{rel}\) denoting pullback from \((K_3,*)\), the first transgression is \(\delta_Ey_{11}=c_{\mathrm{rel}}^*(t_3^4)\) \cite[proof of Lemma~2.4(iii)]{Kachi}. Indeed, \(c_{\mathrm{rel}}^*\) is an isomorphism in degree \(12\), since by \eqref{eq:cover} the positive fiber rows of the relative Serre sequence start in total degree \(3+11\). For the degree-one generators \(x,y\) of \((\mathbb RP^\infty)^2\), the integral Bockstein of \(xy\) reduces to \(x^2y+xy^2\), whose fourth power is nonzero. Thus \(t_3^4\ne0\), whereas \(x_3^4=0\). Exactness and \(H^{11}(\widetilde E)=\F_2y_{11}\) give the transgression.

	Since \(j_-^*U=0\) by \autoref{lem:restriction}, choose \(w\) with \(\delta_-w=(cj_-)_{\mathrm{rel}}^*(t_9^2)\). Squares commute with coboundaries, so by \eqref{eq:base},
	\begin{equation*}
		\delta_-(\Sq^2w)=(cj_-)_{\mathrm{rel}}^*(t_5^4)=\delta_-(\rho\Sq^8y_{11})=\delta_-(\rho y_{19}).
	\end{equation*}
	The image of \(H^{19}(B_-)\) in \(H^{19}(X)\) vanishes. Indeed each monomial in \(A^{19}\) contains \(x_3,x_5\) or \(x_9\), all zero on \(\widetilde E\). By \eqref{eq:thom} the cokernel of \(j_-^*\) embeds via \(\partial_+\) in \(H^{19-b}(B_+)\), zero for equal ranks. For \(m=17\) this group consists of restrictions from \(A^{a+2}\) since \(H^2(B_-)=0\). If \(P_+\ne0\), then \(a=2\) and \(A^4=0\). Otherwise choose \(e\in H^b(B_-)\) with \(\partial_+e=1\). Products of \(e\) with restrictions from \(A^{a+2}\) represent the cokernel and vanish on \(X\) since \(0<a+2\le10\). Exactness gives \(\Sq^2w=\rho y_{19}\).
\end{proof}

As in \eqref{eq:shift}, radial paths identify the lifted disk pairs up to homotopy with disk pairs over \(X,Y\). Denote the lifted maps in \eqref{eq:thom} by tildes. Since \(x_3,x_5,x_9\) vanish on \(\widetilde E\), \autoref{lem:restriction} gives \(\widetilde J_\pm1=0\). Choose \(u\in H^b(X)\) with \(\widetilde\partial_+u=1\).

\begin{lemma}\label{lem:adem}
	Every \(w\in H^{17}(X)\) satisfies \(\Sq^8\Sq^2w=0\).
\end{lemma}

\begin{proof}
	For \(d=18,21,25\) we have
	\begin{equation}\label{eq:gaps}
		H^d(X)=u\,\rho H^{d-b}(\widetilde E).
	\end{equation}
	Indeed \(H^d(\widetilde E)=0\) and \(H^{d-b}(Y)\) consists of restrictions since \(H^{d-m}(X)=0\) by exactness and \eqref{eq:cover} (\(d-m<b\)). Apply \(\widetilde\partial_+\) and the projection formula.

	Thus \(H^{18}(X)=0\). In degrees \(21,25\) the only possible generators are \(u\,\rho y_{11}\) and \(u\,\rho y_{15}\), with \(b=10\) or \(14\). Then \(a=7\) or \(3\), so \(H^2(Y)=0\). Since \(H^{b+2}(\widetilde E)=0\) as well, \(H^{b+2}(X)=0\) and \(\Sq^2u=0\). Both \(\Sq^1,\Sq^2\) kill \(y_{11},y_{15}\) by \eqref{eq:cover}. Hence \(\Sq^2\) vanishes in degrees \(21,25\) on \(X\). Apply the Adem relation
	\begin{equation*}
		\Sq^8\Sq^2=\Sq^2\Sq^8+\Sq^4\Sq^2\Sq^4+(\Sq^9+\Sq^4\Sq^5)\Sq^1
	\end{equation*}
	to \(w\). All terms on the right vanish by these degree calculations.
\end{proof}

\begin{proof}[Completion of the proof of \autoref{thm:main}]
	By \autoref{lem:forced}, \eqref{eq:cover} and \autoref{lem:adem}, \(\rho y_{27}=\Sq^8\Sq^2w=0\). The kernel of \(\rho\) in degree \(27\) consists of \(\widetilde J_+h\) with \(h\in H^{26-b}(Y)\). Evaluating the Mayer--Vietoris coboundary of the product of the boundary pullbacks of \(u,h\) by fiber integration on either side gives
	\begin{equation*}
		\widetilde J_+h=\widetilde J_+(h\,\widetilde\partial_+u)
		=\widetilde J_-(u\,\widetilde\partial_-h).
	\end{equation*}
	By exactness and \eqref{eq:cover}, \(\widetilde\partial_-h\in H^{26-m}(X)\) vanishes unless \(m=17,b=9\). Even then the product lies in \(H^{18}(X)=0\) by \eqref{eq:gaps}. Thus \(\rho\) is injective in degree \(27\), a contradiction.
\end{proof}

\section{Subtorus quotients and infinitely many homotopy types}\label{sec:subtorus}

We first record the lifting property for smooth double disk bundle decompositions along smooth fiber bundles (extending \cite[Proposition~3.1(d)]{DGK}).

\begin{lemma}\label{lem:ddbd-lift}
	Let \(p\colon M\to N\) be a smooth fiber bundle between closed connected smooth manifolds. Every smooth double disk bundle decomposition of \(N\) lifts to one of \(M\) with the same disk fiber dimensions.
\end{lemma}

\begin{proof}
	Write \(N=D_-\cup_\varphi D_+\) with disk bundles \(\rho_\pm\colon D_\pm\to B_\pm\) and inclusions \(i_\pm\colon D_\pm\hookrightarrow N\). Choose smooth interior sections \(s_\pm\) of \(\rho_\pm\) and set \(q_\pm\colon Q_\pm=(i_\pm s_\pm)^*M\to B_\pm\). Since \(\rho_\pm\) is a homotopy equivalence, \(i_\pm\) is smoothly homotopic to \(i_\pm s_\pm\rho_\pm\). Fixing a horizontal distribution for \(p\), parallel transport along these homotopies identifies \(p^{-1}(D_\pm)\) with \(\rho_\pm^*Q_\pm\) over \(D_\pm\). Each \(Q_\pm\) is closed, and projection onto \(Q_\pm\) realizes \(p^{-1}(D_\pm)\) as the pullback disk bundle \(q_\pm^*D_\pm\). Transporting the boundary diffeomorphism and collars gives the lifted decomposition of \(M\).
\end{proof}

\begin{proof}[Proof of \autoref{thm:subtorus}]
	Let \(K=E_7\) or \(E_8\), \(r\ge 1\), and \(G=K^r\). For any proper closed subgroup \(H\subset G\), the bi-invariant metric on \(G\) induces a normal homogeneous metric of nonnegative sectional curvature on \(G/H\). A smooth double disk bundle decomposition of \(G/H\) would lift by \autoref{lem:ddbd-lift} along \(G\to G/H\) to one of \(G\), contradicting \autoref{thm:main}. When \(H\) is connected, the homotopy exact sequence shows \(\pi_1(G/H)=0\).

	Choose a maximal torus \(T_K=\mathfrak t_K/\Lambda_K\) of \(K\), where \(\Lambda_K\) is the coroot (equivalently root) lattice normalized so that roots have squared length \(2\) \cite[Ch.~VI, \S4]{Bourbaki}:
	\begin{align*}
		\Lambda_{E_8}&=\{v\in\Z^8\cup(\Z+\tfrac12)^8:\textstyle\sum_{i=1}^8 v_i\in 2\Z\},\\
		\Lambda_{E_7}&=\Lambda_{E_8}\cap(e_1+e_2)^\perp.
	\end{align*}
	Then \(T_G=T_K^r\) is a maximal torus of \(G=K^r\) with period lattice \(\Lambda_G=\Lambda_K^{\oplus r}\). For a closed subtorus \(S\subset T_G\) with cocharacter lattice \(L_S=\operatorname{Hom}(S^1,S)\subset\Lambda_G\), we identify \(H^4(BS;\Z)=\Sym^2(L_S^*)\) with the group of integral quadratic forms on \(L_S\).

	Since \(K\) is \(2\)-connected with \(H^3(K;\Z)\cong\Z\) and \(H^4(K;\Z)=0\), the K\"unneth theorem gives \(H^1(G;\Z)=H^2(G;\Z)=H^4(G;\Z)=0\) and \(H^3(G;\Z)\cong\Z^r\), with basis \(\gamma_1,\ldots,\gamma_r\) pulled back from the \(r\) factors. The Serre spectral sequence of the homotopy fibration \(G\to G/S\to BS\) yields an isomorphism \(H^2(G/S;\Z)\cong H^2(BS;\Z)=L_S^*\) and an exact sequence
	\begin{equation*}
		0\longrightarrow H^3(G/S;\Z)\longrightarrow H^3(G;\Z)
		\xrightarrow{\ d_4\ } \Sym^2(L_S^*)\longrightarrow H^4(G/S;\Z)\longrightarrow 0.
	\end{equation*}
	For a single factor \(K\) and \(S=T_K\), the Bruhat decomposition of \(K/T_K\) has only even-dimensional cells, so \(H^3(K/T_K;\Z)=0\) and \(H^4(K/T_K;\Z)\) is torsion-free. Hence \(d_4\) sends a generator of \(H^3(K;\Z)\) to a primitive Weyl-invariant quadratic form on \(\Lambda_K\). By irreducibility this form is a multiple of \(Q(v)=\|v\|^2/2\), which is integral on \(\Lambda_K\) and takes the value \(1\) on any root (e.g.\ \(e_3+e_4\)). Thus the multiple is \(\pm 1\). By naturality along \(BS\to BT_G\to BT_K\), we obtain \(d_4(\gamma_\alpha)=\pm Q_\alpha|_{L_S}\), where \(Q_\alpha(v)=\|v^{(\alpha)}\|^2/2\) acts on the \(\alpha\)-th summand of \(\Lambda_K^{\oplus r}\). Consequently, the kernel of the cup product in degree two is
	\begin{equation}\label{eq:cup-kernel}
		\mathcal K(S):=\ker\bigl(\Sym^2 H^2(G/S;\Z)\xrightarrow{\ \smile\ } H^4(G/S;\Z)\bigr)
		=\operatorname{span}_\Z\bigl(Q_1|_{L_S},\ldots,Q_r|_{L_S}\bigr).
	\end{equation}

	Fix any integer \(k\) with \(1\le k\le r\operatorname{rank}K-1\). Write \(k=k_1+\cdots+k_r\) with \(1\le k_1\le\operatorname{rank}K-1\) and \(0\le k_\alpha\le\operatorname{rank}K\) for \(\alpha\ge 2\). (Explicitly, if \(\operatorname{rank}K\nmid k\), set \(k_1=k\bmod\operatorname{rank}K\) and set \(\lfloor k/\operatorname{rank}K\rfloor\) of the remaining \(k_\alpha\) equal to \(\operatorname{rank}K\); if \(k=q\operatorname{rank}K\), set \(k_1=1\), \(k_2=\operatorname{rank}K-1\), and \(q-1\) other \(k_\alpha\) equal to \(\operatorname{rank}K\).) Choose a basis \(v_1,\ldots,v_{\operatorname{rank}K}\) of \(\Lambda_K\) consisting of simple roots. For \(m\ge 1\), define the primitive rank-\(k_1\) sublattice
	\begin{equation*}
		L_{1,m}=\sum_{i=1}^{k_1-1}\Z v_i+\Z(v_{k_1}+mv_{k_1+1})\subset\Lambda_K,
	\end{equation*}
	and let \(S_{1,m}\subset T_K\) be the corresponding \(k_1\)-dimensional subtorus. For each \(\alpha\ge 2\), fix a primitive rank-\(k_\alpha\) sublattice \(L_\alpha\subset\Lambda_K\) (taking \(L_\alpha=0\) when \(k_\alpha=0\)) with corresponding subtorus \(S_\alpha\subset T_K\), and set
	\begin{equation*}
		S_m=S_{1,m}\times S_2\times\cdots\times S_r\subset T_G.
	\end{equation*}
	Let \(I=\{\alpha\in\{1,\ldots,r\}:k_\alpha>0\}\), so \(1\in I\) and \(L_{S_m}=\bigoplus_{\alpha\in I}L_\alpha\).

	By \eqref{eq:cup-kernel}, \(\mathcal K(S_m)=\bigoplus_{\alpha\in I}\Z Q_\alpha\), where each \(Q_\alpha\) is positive definite on \(L_\alpha\) and vanishes on \(\bigoplus_{\beta\ne\alpha}L_\beta\). Inside \(\mathcal K(S_m)\otimes\R\subset\Sym^2(L_{S_m}^*\otimes\R)\), a linear combination \(\sum_{\alpha\in I}c_\alpha Q_\alpha\) is positive semidefinite if and only if \(c_\alpha\ge 0\) for all \(\alpha\in I\). Hence the nonzero semidefinite forms in \(\mathcal K(S_m)\otimes\R\) form two opposite simplicial cones \(\mathcal C\cup(-\mathcal C)\), where \(\mathcal C=\sum_{\alpha\in I}\R_{\ge 0}Q_\alpha\setminus\{0\}\). The extreme rays of \(\mathcal C\) are \(\R_{>0}Q_\alpha\) (\(\alpha\in I\)), and because \(\{Q_\alpha\}_{\alpha\in I}\) is a \(\Z\)-basis of \(\mathcal K(S_m)\), the unique primitive element of the lattice \(\mathcal K(S_m)\) on each extreme ray is precisely \(Q_\alpha\).

	It follows that the total quadratic form \(Q_{\mathrm{tot}}=\sum_{\alpha\in I}Q_\alpha\) is determined up to overall sign and \(\mathrm{GL}_k(\Z)\)-equivalence by the graded integral cohomology ring \(H^*(G/S_m;\Z)\). Polarizing \(Q_{\mathrm{tot}}\) gives the block-diagonal bilinear form \(B_{\mathrm{tot}}(u,v)=Q_{\mathrm{tot}}(u+v)-Q_{\mathrm{tot}}(u)-Q_{\mathrm{tot}}(v)\), whose absolute determinant
	\begin{equation*}
		|\det B_{\mathrm{tot}}|
		=\bigl\|v_1\wedge\cdots\wedge v_{k_1-1}\wedge(v_{k_1}+mv_{k_1+1})\bigr\|^2
		\cdot\prod_{\alpha\in I\setminus\{1\}}\operatorname{Gram}(L_\alpha)
	\end{equation*}
	is therefore a homotopy invariant of \(G/S_m\). The second factor is a fixed positive integer, while the first is a quadratic polynomial in \(m\) with positive leading coefficient, hence strictly increasing for all sufficiently large \(m\). Thus the quotients \(G/S_m\) have pairwise distinct homotopy types for all sufficiently large \(m\).

	For \(K=E_7\) (\(\dim E_7=133\), \(\operatorname{rank}E_7=7\)), letting \(k\) vary over \(1\le k\le 7r-1\) realizes every dimension in the interval \([126r+1,\,133r-1]\). Consecutive intervals overlap with no gap whenever \(126(r+1)+1\le 133r\), that is, for all \(r\ge 19\). Since \(126\cdot 19+1=2395\), we obtain infinitely many pairwise non-homotopy-equivalent counterexamples in every dimension \(n\ge 2395\). (For \(K=E_8\), the intervals \([240r+1,\,248r-1]\) overlap for all \(r\ge 31\), covering every dimension \(n\ge 7441\).)

	Finally, for any proper closed connected semisimple subgroups \(H_2,\ldots,H_r\subset E_7\), each quotient \(E_7/H_\alpha\) is simply connected with \(H^2(E_7/H_\alpha;\Z)=0\). For \(M_m=(E_7/S_{1,m})\times\prod_{\alpha=2}^r(E_7/H_\alpha)=E_7^r/(S_{1,m}\times H_2\times\cdots\times H_r)\), the K\"unneth theorem shows that \(\pr_1^*\) is an isomorphism on \(H^2(-;\Z)\) and injective on \(H^4(-;\Z)\), so the cup-product kernel remains \(\Z(Q_1|_{L_{1,m}})\) and the Gram determinant of \(L_{1,m}\) still distinguishes infinitely many homotopy types. Using small semisimple quotients such as \(E_7/E_6\) (of dimension \(55\)) yields infinite families in lower dimensions as well.
\end{proof}

\section{A \texorpdfstring{\(24\)}{24}-dimensional biquotient counterexample}\label{sec:24dim}

In this section we prove \autoref{thm:24dim}. Let \(S^1\) act on \(\R^{10}=\mathbb C^5\) by scalar multiplication, and use the block diagonal inclusion of \(\SO(5)\times\SO(5)\) in \(\SO(10)\). The circle acts freely on the oriented Grassmannian \(\SO(10)/(\SO(5)\times\SO(5))\): a nonreal scalar preserving a real \(5\)-plane would make it a complex subspace, and \(-1\) reverses the orientation of a \(5\)-plane (see also \cite[Proposition~4.4]{EKS}). Thus \(X=S^1\backslash\SO(10)/(\SO(5)\times\SO(5))\) is a closed manifold of dimension \(45-2\cdot 10-1=24\), carrying a metric of nonnegative sectional curvature induced by Riemannian submersion from \(\SO(10)\) with a bi-invariant metric.

We work with the principal bundle
\begin{equation*}
	H=S^1\times\SO(5)\longrightarrow
	V=V_5(\R^{10})=\SO(10)/\SO(5)
	\xrightarrow{\ \pi\ } X,
\end{equation*}
where the two factors of \(H\) act by scalar multiplication and change of frame. Since \(V\) is \(4\)-connected and \(H\) is connected, \(X\) is simply connected.

\subsection{Possible sphere-fiber dimensions and cohomology of \texorpdfstring{\(X\)}{X}}
Rationally, \(\SO(10)\) has generators in degrees \(3,7,9,11,15\), and the block inclusion of \(\SO(5)\) induces isomorphisms on rational homotopy in degrees \(3,7\). The homotopy exact sequences yield
\begin{equation*}
	\pi_j(X)\otimes\Q=
	\begin{cases}
		\Q & j=2,4,8,9,11,15,\\
		0 & \text{otherwise}.
	\end{cases}
\end{equation*}
Then by \cite[Proposition~32.16]{FHT}, \(\chi(X)=(2^4\cdot 5!)/(2^2\cdot 2!)^2=30\).

Suppose \(X=DB_-\cup_L DB_+\), where the two smooth disk bundles have ranks \(l_\pm+1\). By \cite[Propositions~4.1, 4.2]{DGK} we may take \(B_\pm\) connected and \(1\le l_-\le l_+\). Write \(p_\pm\colon L\to B_\pm\) for the sphere bundle projections, and set \(s=l_-+l_+\). By the Grove--Halperin classification \cite[Theorems~4.4, 4.11, Table~1]{DGK}, a loop factor \(\Omega S^n\) of the homotopy fiber of \(L\hookrightarrow X\) requires \(n\) (for \(n\) odd) or \(2n-1\) (for \(n\) even) to lie in \(\{9,11,15\}\), so \(n\in\{6,8,9,11,15\}\). Both \(l_\pm\) cannot be even, since then \(B_\pm,L\) would be odd-dimensional and \(\chi(X)=0\). The ordinary orientable row has \(n=s+1\); the extra row with \(l_-=l_+\) odd has \(n=l_-+1\) and adds no new pair; the rows with \(l_-=l_+=1\) yield \(n=3,5,7\); and the nonorientable unequal-fiber row has \(l_-=1\), \(l_+>1\) odd, and \(n=2l_++3\), producing \((1,3)\). The complete list of surviving pairs is
\begin{equation}\label{eq:24-pairs}
	\begin{array}{c|l|l}
		s & (l_-,l_+) & \text{orientability of the sphere bundles}\\ \hline
		4 & (1,3) & \text{only }p_-\text{ orientable}\\
		5 & (1,4),(2,3) & \text{both orientable}\\
		7 & (1,6),(2,5),(3,4) & \text{both orientable}\\
		8 & (1,7),(3,5) & \text{both orientable}\\
		10 & (1,9),(3,7),(5,5) & \text{both orientable}\\
		14 & (1,13),(3,11),(5,9),(7,7) & \text{both orientable}
	\end{array}
\end{equation}
For \((1,3)\), \(\pi_1(L)\to\pi_1(B_+)\) is an isomorphism, so van Kampen implies \(\pi_1(B_-)=0\).

For the remainder of this section, all cohomology is taken with coefficients in \(\F_2\). Write \(x\) for the mod \(2\) reduction of the first Chern class of the \(S^1\)-factor and \(a,b,c,d\) for \(w_2,w_3,w_4,w_5\) of the \(\SO(5)\)-factor, so that
\begin{equation*}
	R=H^*(BH)=\F_2[x,a,b,c,d],\qquad (|x|,|a|,|b|,|c|,|d|)=(2,2,3,4,5).
\end{equation*}
We use the same letters for the pullbacks of \(x,a,b,c,d\) along the classifying map \(X\to BH\). By \cite[Theorem~2.1]{KNT},
\begin{equation}\label{eq:24-stiefel}
	H^*(V)=\Lambda(v_5,v_6,v_7,v_8,v_9),\qquad \Sq^j v_i=\binom{i}{j}v_{i+j},
\end{equation}
where \(|v_i|=i\) and \(v_k=0\) for \(k>9\).

\begin{lemma}\label{lem:24-ss}
	In the Serre spectral sequence of \(V\to EH\times_H V\simeq X\to BH\), the classes \(v_i\) are transgressive, with \(d_{i+1}v_i=f_{i+1}\) modulo the preceding relations, where
	\begin{equation}\label{eq:24-fs}
		\begin{aligned}
			f_6&=a^3+a^2x+b^2+cx, & f_7&=a^2b+dx,\\
			f_8&=xb^2+c^2+a^2c+axc+x^4, & f_9&=xbc+(a^2+ax)d,\\
			f_{10}&=d^2+xbd+x^5.
		\end{aligned}
	\end{equation}
	In particular, \(H^*(X)=R/(f_6,f_7,f_8,f_9,f_{10})\) and \(\pi^*\) is zero in positive degrees.
\end{lemma}

\begin{proof}
	The oriented \(5\)-plane bundle associated to the \(\SO(5)\)-factor and its orthogonal complement sum to the real bundle underlying five copies of the complex line bundle associated to the \(S^1\)-factor. The components in degrees \(2\) through \(5\) of the complementary total Stiefel--Whitney class are \(x+a,b,c+a^2+ax,d+xb\). Equating the product to \((1+x)^5\) in degrees \(6\) through \(10\) yields \eqref{eq:24-fs}, so all five polynomials vanish on \(X\).

	To see that \(f_6,\ldots,f_{10}\) form a regular sequence, insert a degree-marking variable \(z\) at a common zero over \(\overline{\F}_2\). Two polynomials of degree at most \(5\) with constant term \(1\) and no linear term have product \((1+xz^2)^5=(1+\sqrt{x}\,z)^{10}\). If \(x\ne 0\), each must equal \((1+\sqrt{x}\,z)^5\), which has a nonzero linear term; if \(x=0\), both are constant. Thus the origin is the only common zero, so \(f_6,\ldots,f_{10}\) form a homogeneous system of parameters in \(R\), hence a regular sequence.

	Each \(f_k\) must die in the base row. Only \(d_r\) with \(6\le r\le k\le 10\) can hit \((k,0)\), and \(H^{r-1}(V)=\langle v_{r-1}\rangle\) in this range. For \(6\le r<k\), \(v_{r-1}\) survives to \(E_r\) by induction. Thus \(E_r^{k-r,r-1}\) is spanned by products of \(v_{r-1}\) with base classes, so the earlier images in degree \(k\) lie in \((f_6,\ldots,f_{k-1})\) by multiplicativity. By regularity \(f_k\) is still nonzero in \(E_k^{k,0}\). Thus \(v_{k-1}\) survives to \(d_k\) and hits \(f_k\) modulo \((f_6,\ldots,f_{k-1})\). Multiplicativity and regularity remove one exterior generator and impose one relation at each step, leaving only the base row.
\end{proof}

\subsection{The first nonzero Gysin degree on \texorpdfstring{\(V\)}{V}}
Let \(i_\pm\colon B_\pm\hookrightarrow X\) be smooth interior sections and lift the decomposition along \(\pi\colon V\to X\) as in \autoref{lem:ddbd-lift}. The homotopies there may be taken relative to the sections, since the inclusion of each section into its disk bundle is both a cofibration and a homotopy equivalence. Write \(\widetilde B_\pm=\pi^{-1}(i_\pm(B_\pm))\) and \(\widetilde L=\pi^{-1}(L)\). Denote the inclusions by \(\widetilde i_\pm\colon\widetilde B_\pm\hookrightarrow V\) and the pullbacks of \(p_\pm\) along \(\widetilde B_\pm\to B_\pm\) by \(\widetilde p_\pm\colon\widetilde L\to\widetilde B_\pm\).

Set \(A=(i_-)_!1\), \(B=(i_+)_!1\), so \(AB=0\). By \autoref{lem:24-ss} and naturality, both lifted Gysin maps annihilate \(1\). By self-intersection, \(\widetilde i_\pm^*(\widetilde i_\pm)_!u=u\,\widetilde i_\pm^*(\widetilde i_\pm)_!1=0\). Thus each Gysin image is contained in the other by the two Thom sequences. Their common image is a square-zero, \(\Sq\)-stable ideal
\begin{equation}\label{eq:24-I}
	I=\im(\widetilde i_-)_!=\ker\widetilde i_+^*=\im(\widetilde i_+)_!=\ker\widetilde i_-^*,
\end{equation}
where \(I^q=I\cap H^q(V)\). Since \((\widetilde i_-)_!\) and \(\widetilde i_-^*\) are adjoint under Poincar\'e duality on \(V\) and \(\widetilde B_-\), \eqref{eq:24-I} implies \((I^q)^\perp=I^{35-q}\) on the \(35\)-manifold \(V\). Thus
\begin{equation}\label{eq:24-pd}
	\dim I^q+\dim I^{35-q}=\dim H^q(V).
\end{equation}
The Thom sequence on \(V\) (and its companion with signs exchanged) takes the form
\begin{equation}\label{eq:24-thom}
	0\longrightarrow H^q(V)/I^q\longrightarrow H^q(\widetilde B_-)
	\xrightarrow{\ \partial\ } H^{q-l_+}(\widetilde B_+)
	\xrightarrow{\ (\widetilde i_+)_!\ } I^{q+1}\longrightarrow 0,
\end{equation}
where \(\partial=(\widetilde p_+)_!\widetilde p_-^*\) and \(\partial'=(\widetilde p_-)_!\widetilde p_+^*\). We use \(\partial,\partial'\) also before pullback.

Let \(m\) be the least degree with \(I^m\ne 0\). Regard \(H^*(\widetilde B_\pm)\) as an \(H^*(V)\)-module by restriction and put
\begin{equation*}
	\overline H^*(\widetilde B_\pm)
	=H^*(\widetilde B_\pm)\big/\bigl(H^{>0}(V)H^*(\widetilde B_\pm)\bigr).
\end{equation*}
For \(z\in H^*(B_\pm)\), write \(\widetilde z\) for its pullback to \(\widetilde B_\pm\) and \([\widetilde z]\) for its class in this quotient.

\begin{lemma}\label{lem:24-degree}
The first nonzero component \(I^m\) is one-dimensional, and \(I^{m+1}=I^{m+2}=I^{m+3}=I^{m+4}=0\).
The only possibilities for \((s,m)\) are \((7,8)\), \((8,9)\) and \((4,9)\). Moreover, for either sign the composite
	\begin{equation}\label{eq:24-pullback}
		H^{m-l_\pm-1}(B_\pm)\longrightarrow H^{m-l_\pm-1}(\widetilde B_\pm)
		\longrightarrow\overline H^{m-l_\pm-1}(\widetilde B_\pm)
	\end{equation}
	of pullback and passage to the quotient is zero.
\end{lemma}

\begin{proof}
	Since \(V\) is \(4\)-connected and \(\dim H^{17}(V)=1\), we have \(5\le m\le 18\) by \eqref{eq:24-pd}. For \(1\le q\le m+3\), \eqref{eq:24-thom} induces a short exact sequence
	\begin{equation}\label{eq:24-quotient}
		0\longrightarrow\overline H^q(\widetilde B_-)
		\xrightarrow{\ \partial\ }\overline H^{q-l_+}(\widetilde B_+)
		\xrightarrow{\ (\widetilde i_+)_!\ } I^{q+1}\longrightarrow 0.
	\end{equation}
	Indeed, \(\partial\) and \((\widetilde i_+)_!\) are \(H^*(V)\)-linear by the projection formula. Consider a product \(\eta z\) in degree \(q-l_+\) with \(0\ne\eta\in H^r(V)\), \(r>0\). Then \(r\ge 5\), so \(q+1-r<m\) and \((\widetilde i_+)_!z\in I^{q+1-r}=0\). Thus \((\widetilde i_+)_!\) kills all such products, establishing exactness at the middle and right terms.

	For injectivity, suppose \(\partial y=\sum\eta z\) is a sum of such products. For each summand the same vanishing and \eqref{eq:24-thom} in degree \(q-r\) furnish \(w\) with \(\partial w=z\). Then \(y-\sum\eta w\) comes from \(H^q(V)\) by \eqref{eq:24-thom}. Since \(q>0\), this proves that \(y\) represents zero in the quotient.

	For \(1\le q\le m-2\), \eqref{eq:24-quotient} and its companion with signs exchanged induce shift isomorphisms. Both lifted bases are connected since \(H\) and \(B_\pm\) are connected. Starting with \(\overline H^0(\widetilde B_\pm)=\F_2\) and taking negative degrees to be zero, we find that through degree \(m-2\) the nonzero components are one-dimensional and occur precisely in the degrees
	\begin{equation}\label{eq:24-generator}
		\begin{array}{c|ccccccc}
			\overline H^*(\widetilde B_-) & 0 & l_+ & s & s+l_+ & 2s & 2s+l_+ & \ldots\\
			\overline H^*(\widetilde B_+) & 0 & l_- & s & s+l_- & 2s & 2s+l_- & \ldots
		\end{array}.
	\end{equation}

	At \(q=m-1\) both middle terms surject onto \(I^m\ne 0\). They have positive degree since the units push forward to zero. Thus both are one-dimensional and map isomorphically onto \(I^m\), whence \(\dim I^m=1\) and \(\overline H^{m-1}(\widetilde B_\pm)=0\). For \(z\in H^{m-l_\pm-1}(B_\pm)\), naturality and \autoref{lem:24-ss} imply
	\begin{equation*}
		(\widetilde i_\pm)_!\widetilde z=\pi^*((i_\pm)_!z)=0.
	\end{equation*}
	The isomorphisms just proved therefore imply \eqref{eq:24-pullback}.

	Now \(m-1-l_+\) occurs in the second row of \eqref{eq:24-generator} and \(m-1-l_-\) in the first. Hence \(m-1\ge s\) and the residue of \(m-1\) modulo \(s\) belongs to \(\{0,l_+\}\cap\{0,l_-\}\). Thus \(s\mid(m-1)\) if \(l_-<l_+\), and \(l_-\mid(m-1)\) if \(l_-=l_+\).

	By the divisibility conditions above, the last entry of the second row of \eqref{eq:24-generator} below \(m-1\) is \(m-1-l_+\). Together with \(\overline H^{m-1}(\widetilde B_+)=0\) this implies
	\begin{equation*}
		\overline H^j(\widetilde B_+)=0\quad(m-l_+\le j\le m-1),
	\end{equation*}
	and similarly with signs exchanged. At \(q=m\) both middle terms in \eqref{eq:24-quotient} and its companion vanish, so \(\overline H^m(\widetilde B_\pm)=I^{m+1}=0\). Repeating this for \(q=m+1,m+2,m+3\) proves the asserted vanishing.

	If \(14\le m\le 16\), then \(I^{17}=I^{18}=0\). If \(m=17,18\), then \(I^{16}=I^{19}=0\). Both contradict \eqref{eq:24-pd} since \(H^{17}(V)=\langle v_8v_9\rangle\) and \(H^{16}(V)=\langle v_7v_9\rangle\).

	The divisibilities above and \eqref{eq:24-pairs} now leave \(m=5,6,8,9,11,13\). By \eqref{eq:24-I}, \(I\) is a kernel of restriction and hence \(\Sq\)-stable. Since \(I^{m+1}=I^{m+2}=0\), both \(\Sq^1\) and \(\Sq^2\) annihilate \(I^m\). By \eqref{eq:24-stiefel},
	\begin{equation*}
		\Sq^1v_5=v_6,\qquad \Sq^2v_6=v_8,\qquad \Sq^2(v_5v_6)=v_5v_8.
	\end{equation*}
	This excludes \(5,6,11\). In degree \(13\), the two basis elements \(v_5v_8,v_6v_7\) have the same nonzero \(\Sq^1\), while \(\Sq^2(v_5v_8+v_6v_7)=v_7v_8+v_6v_9\ne 0\). Thus \(m=8\) or \(9\), leaving the stated pairs.
\end{proof}

\subsection{Products in low degrees on \texorpdfstring{\(X\)}{X}}
\begin{lemma}\label{lem:24-products}
	Multiplication by \(x\) is injective on \(H^q(X)\) for \(q\le 8\). A basis for \(H^{10}(X)\) is given by
	\begin{equation*}
		a^ix^{5-i}\ (0\le i\le 5),\qquad a^ix^{3-i}c\ (0\le i\le 3),\qquad abd.
	\end{equation*}
\end{lemma}

\begin{proof}
	First impose only \(f_6,f_8,f_{10}\) in \(R\). Substituting for \(b^2\) in \(f_8\), we can write these relations as
	\begin{equation}\label{eq:24-even}
		\begin{aligned}
			c^2&=(a^2+ax+x^2)c+xa^2(a+x)+x^4,\\
			b^2&=a^2(a+x)+xc,\qquad d^2=xbd+x^5.
		\end{aligned}
	\end{equation}
	Adjoining \(c,b,d\) in this order by monic quadratic relations produces a free \(\F_2[a,x]\)-module with basis \(b^ic^jd^k\), \(0\le i,j,k\le 1\).

Let $y$ be a homogeneous element of this intermediate ring with $|y|\le 8$ and suppose that $xy\in(f_7,f_9)$.
By homogeneity, we may write $xy=Pf_7+Qf_9$ with homogeneous
coefficients $P,Q$ of degrees at most $3,1$, respectively. Modulo \(x\), the products of \(f_7\) with \(1,a,b\) and of \(f_9\) with \(1\) become \(a^2b,a^3b,a^5,a^2d\), respectively. These are linearly independent by the above basis. Hence \(P,Q\) are both divisible by \(x\). As the intermediate ring is free over \(\F_2[a,x]\), we may cancel \(x\), obtaining \(y\in(f_7,f_9)\).

	In degree \(10\) the intermediate ring has the indicated basis elements and \(xbd\). Since \(R^1=0\) and \(R^3=\langle b\rangle\), imposing \(f_7,f_9\) adds only the relation \(bf_7=0\), i.e., \(xbd=a^2b^2\). By \eqref{eq:24-even} the latter expression involves only the stated basis elements.
\end{proof}

\subsection{Completion of the proof of \autoref{thm:24dim}}
\begin{proof}[Proof of \autoref{thm:24dim}]
	Let \(\nu_\pm\) be the normal bundles of \(i_\pm\). The fiber orientation system of \(p_\pm\) agrees with that of \(\nu_\pm\), by comparison of the boundary and a small normal sphere in each punctured disk fiber.

	First suppose \(m=s+1\), so \(s=7\) or \(8\) by \autoref{lem:24-degree}. If \(A=0\), the Thom sequence on \(X\) provides \(T\in H^{l_-}(B_+)\) with \(\partial'T=1\). Its pullback is nonzero in \(\overline H^{l_-}(\widetilde B_+)\), since \(\partial'\) still takes it to \(1\) by \eqref{eq:24-quotient} with signs exchanged. This contradicts \eqref{eq:24-pullback} since \(m-l_+-1=l_-\). Hence \(A\ne 0\), and likewise \(B\ne 0\).

	By \eqref{eq:24-pairs}, \(\nu_-\) is orientable, \(|A|\in\{2,3,4\}\) and \(l_+>2\). Thus \(H^2(X)\to H^2(B_-)\) is onto by the Thom sequence. Thom's identity \cite[\S8]{MS} and the projection formula imply
	\begin{equation*}
		\Sq^1A=0,\qquad \Sq^2A=(i_-)_!w_2(\nu_-)\in A H^2(X).
	\end{equation*}
	By the Wu formula, \(\Sq^1a=b\), \(\Sq^1c=d\) and \(\Sq^2b=ab+d\). Since \(\Sq^1x=0\), the first condition leaves \(x\), \(b\) and the nonzero elements of \(\langle a^2,x^2\rangle\). The second excludes \(b\), since \(ab+d\notin bH^2(X)\). In degree \(4\) the Cartan formula yields
	\begin{equation*}
		\Sq^2(a^2)=b^2=a^2(a+x)+xc,\qquad \Sq^2(x^2)=0.
	\end{equation*}
	For \(A\in\langle a^2,x^2\rangle\), the subspace \(A H^2(X)\) consists of polynomials in \(a,x\). The only relation in degree \(6\) is \(f_6=0\), so \(xc\) is independent of the degree-\(6\) monomials in \(a,x\). This excludes the \(a^2\) term.

	Thus \(A=x\) or \(x^2\). Since \(|A|+|B|=s+2\le 10\), we may cancel \(x\) in \(AB=0\) once or twice by \autoref{lem:24-products}. This forces \(B=0\), a contradiction.

	It remains to consider \((l_-,l_+)=(1,3)\) and \(m=9\). Here \(T=w_1(\nu_+)\ne 0\) by \eqref{eq:24-pairs}. Since \(H^1(X)=0\), the Thom sequence forces \(\partial'T=1\). Also \(\partial'(T^2)=0\) since \(H^1(B_-)=0\), so \(T^2=i_+^*e\) for some \(e\in H^2(X)\). By Thom's identity and self-intersection,
	\begin{equation*}
		C=(i_+)_!T=\Sq^1B,\qquad C^2=(i_+)_!(T^2i_+^*B)=B^2e.
	\end{equation*}
	Write \(B=\alpha c+\beta ax+\gamma a^2+\delta x^2\), so \(C=\alpha d+\beta bx\). By \eqref{eq:24-even} and \(xbd=a^2b^2\),
	\begin{equation*}
		C^2=(\alpha a^2+\beta x^2)b^2+\alpha x^5,\qquad
		B^2=\alpha c^2+\beta a^2x^2+\gamma a^4+\delta x^4.
	\end{equation*}
	Substituting for \(b^2,c^2\) and comparing only the coefficients of \(c\) in \(C^2=B^2e\) using \autoref{lem:24-products} yields
	\begin{equation*}
		x(\alpha a^2+\beta x^2)=\alpha(a^2+ax+x^2)e.
	\end{equation*}
	If \(\alpha=1\), the irreducible quadratic \(a^2+ax+x^2\) cannot divide \(x(a+\beta x)^2\). Hence \(\alpha=\beta=0\), so \(C=0\) and \(B\in\langle a^2,x^2\rangle\). Now \(B^2e=0\) in \(\F_2[a,x]\) by \autoref{lem:24-products}, forcing \(B=0\) or \(e=0\).

	Since \(C=0\), the Thom sequence supplies \(u\in H^4(B_-)\) with \(\partial u=T\). Suppressing pullbacks to \(L\), where \(p_-^*i_-^*e=p_+^*i_+^*e\), we obtain by the projection formula
	\begin{equation*}
		(p_+)_!(Tu)=T\partial u=T^2=i_+^*e,\qquad (p_-)_!(Tu)=u\partial'T=u.
	\end{equation*}
	If \(e=0\), use \(Tu\). If \(e\ne 0\), then \(B=0\), so choose \(t_0\in H^3(B_-)\) with \(\partial t_0=1\) and use \(Tu+et_0\). The correction term integrates to \(i_+^*e\) along \(p_+\) and to zero along \(p_-\), since it comes from \(B_-\). In either case the class on \(L\) integrates to zero along \(p_+\), so by the Gysin sequence it is the pullback of some \(z\in H^5(B_+)\). Integrating along \(p_-\) yields \(\partial'z=u\).

	Finally, the boundary pullbacks and fiber integrations commute with pullback along \(\pi\). Thus in \eqref{eq:24-quotient} and its companion the lifted classes satisfy
	\begin{equation*}
		[\widetilde z]\xrightarrow{\ \partial'\ }[\widetilde u]
		\xrightarrow{\ \partial\ }[\widetilde T]\xrightarrow{\ \partial'\ }1.
	\end{equation*}
	In particular \([\widetilde z]\ne 0\) in \(\overline H^5(\widetilde B_+)\), contradicting \eqref{eq:24-pullback} since \(m-l_+-1=5\).
\end{proof}

\section{The symmetric space \texorpdfstring{\(\mathrm{EI}\)}{EI}}\label{sec:ei}

In this section we prove that the \(42\)-dimensional simply connected symmetric space \(M=\mathrm{EI}=E_6/\operatorname{PSp}(4)\) admits no smooth double disk bundle decomposition. We first record two general algebraic lemmas on Jordan blocks and the two Thom sequences.

\begin{lemma}\label{lem:ei-trace}
	Let \(T\) be a finite-dimensional nonnegatively graded unital algebra over a field \(k\) of characteristic \(p>0\). Suppose that \(E\colon T\to T\) is a nilpotent linear operator and \(M\colon T\to T\) satisfies \(EM-ME=\mathrm{id}_T\). Then the length of each Jordan block of \(E\) is divisible by \(p\).
\end{lemma}

\begin{proof}
	In a Jordan basis \(E=\bigoplus_i J_i\) with block lengths \(m_i\), the diagonal blocks \(M_{ii}\) of \(M\) satisfy \(J_iM_{ii}-M_{ii}J_i=I_{m_i}\) \cite{Feinberg}. Taking traces gives \(m_i\cdot 1_k=0\), hence \(p\mid m_i\).
\end{proof}

Suppose a closed manifold \(M\) has a smooth double disk bundle decomposition \(M=D_-\cup_L D_+\) over connected bases \(A=B_-\) and \(C=B_+\), with sphere-fiber dimensions \(r,s\ge 1\) and \(h=r+s\). Taking smooth interior sections \(i_A\colon A\hookrightarrow M\) and \(i_C\colon C\hookrightarrow M\) with normal bundles \(\nu_A,\nu_C\) and sphere projections \(p\colon L\to A\), \(q\colon L\to C\), we write \(d_A=q_!p^*\), \(d_C=p_!q^*\), \(g_A=i_{A!}1\), and \(g_C=i_{C!}1\). For a graded vector space \(V\) over \(k\), put \(P_V(t)=\sum_n(\dim_k V^n)t^n\).

\begin{lemma}\label{lem:ei-two-thom}
	Over any field \(k\) for which \(\nu_A,\nu_C\) are orientable, let \(E=d_Cd_A\) on \(H^*(A;k)\), \(H=H^*(M;k)\), and \(J=g_CH\). Then
	\begin{equation}\label{eq:ei-kernel-cokernel}
		P_{\ker E}(t)+t^{h+1}P_{H^*(A;k)/EH^*(A;k)}(t)
		=(1+t^s)P_H(t)-(1+t^{-1})P_J(t).
	\end{equation}
	In particular, the right-hand side is a sum of binomials \(t^j+t^{j+mh+1}\) with \(m\ge 1\), where \(m\) ranges over the Jordan block lengths of \(E\).
\end{lemma}

\begin{proof}
	Let \(i_n=\dim(\ker i_C^*)^n\), \(j_n=\dim(\ker i_A^*)^n\), \(b_n=\dim H^n\), and \(\mu_n=\dim J^n\). The projection formula implies \(\ker d_C\cap\im d_A=i_C^*\Ann_H(g_C)\) and \(\ker i_C^*\subset\Ann_H(g_C)\). Since \(\dim\Ann_H(g_C)^{n-s}=b_{n-s}-\mu_{n+1}\), exactness of the Thom sequences yields
	\begin{equation*}
		\dim(\ker E)^n=b_n-j_n+b_{n-s}-\mu_{n+1}-i_{n-s}.
	\end{equation*}
	For the cokernel, \(H^{n-h-1}(A;k)/\im d_C\) has dimension \(i_{n-s}\). In the same degree, \(\im d_C/\im E\) is the quotient of \(H^{n-s-1}(C;k)\) by \(\ker d_C+\im d_A\), which \(i_{C!}\) identifies with \((\ker i_A^*)^n/J^n\) of dimension \(j_n-\mu_n\). Adding these contributions establishes \eqref{eq:ei-kernel-cokernel}. Since \(E\) has degree \(-h\), each Jordan block of length \(m\) and lowest degree \(j\) contributes \(t^j+t^{j+mh+1}\).
\end{proof}

\subsection{Possible ranks and degree pairings on \texorpdfstring{\(\mathrm{EI}\)}{EI}}
For \(M=\mathrm{EI}=E_6/\operatorname{PSp}(4)\), the homotopy exact sequence shows \(\pi_1(M)=0\) and \(\pi_2(M)\cong\Z/2\). By Ishitoya \cite[Theorem~2]{Ishitoya},
\begin{equation}\label{eq:ei-rat}
	H^*(\mathrm{EI};\Q)=\Q[x]/(x^3)\otimes\Lambda(y,z),\qquad |x|=8,\quad |y|=9,\quad |z|=17,
\end{equation}
so the odd rational homotopy degrees of \(\mathrm{EI}\) are \(9,17,23\). By the Grove--Halperin classification \cite[Theorems~4.4, 4.11, Table~1]{DGK}, any smooth double disk bundle decomposition with \(1\le r\le s\) satisfies either:
\begin{itemize}
	\item both bundles are orientable and \(r+s\in\{8,11,16,22\}\) or \(r=s\in\{2,8,16,22\}\); or
	\item \((r,s)=(1,3)\) or \((1,7)\), with \(\nu_A\) orientable and \(\nu_C\) nonorientable.
\end{itemize}

Apply \autoref{lem:ei-two-thom} to either ordering of the bases, taking \((d,g)=(r,g_A)\) or \((s,g_C)\). With \(\mu_j=\dim(gH)^j\), the multiplicities \(f_j=b_j+b_{j-d}-\mu_j-\mu_{j+1}\) are paired at distances \(mh+1\).

First let \(h=11,22\) and take \(k=\Q\), \(d=r\). By \eqref{eq:ei-rat}, \(f_{17}\ge 2\) except possibly for \((7,15)\) (since \(g_A=0\) unless \(r=7,8\), and for \(r=8\) we have \(\mu_{17}\le b_8=1\) and \(\mu_{18}=0\)). When \(h=11\), the possible partners \(5,29,40\) have total multiplicity \(0,0,1,2,1\) for \(r=1,\ldots,5\); when \(h=22\), the only partner is \(40\) with multiplicity at most \(b_{40-r}\le 1\). Thus only \((4,7)\) and \((7,15)\) survive among \(h=11,22\).

Now work over \(\F_2\) unless stated otherwise. By \cite[Theorems~1--2 and Lemma~5]{Ishitoya}, \(b_j=b_{42-j}\) and
\begin{equation*}
	(b_0,\ldots,b_{21})=(1,0,1,1,1,2,1,1,2,1,1,2,1,2,3,2,3,4,2,3,3,2).
\end{equation*}
Choose generators \(x_j\) in degrees \(2,3,5,9,11,13,15,17,21,23\) such that \(x_3=\Sq^1x_2\) and
\begin{equation*}
	\Sq^{j-1}x_j=x_{2j-1}\ (j=3,5,9),\quad
	x_3^2=x_2^3,\quad x_5^2=x_2^5=x_2^2x_j=0\ (j=3,5,9,11,15,17).
\end{equation*}
By the Thom sequence, \(w_r(\nu_A)\) is a restriction if \(r<s\), or if \(r=s\) and \(g_C\ne 0\). Whenever \(w_r(\nu_A)\) is a restriction, we have \(g_A=0\) for \(r\in\{1,2,3,4,6,8\}\): indeed \(\nu_A\) is orientable and \(H^j(M;\Z)=0\) for \(j=2,4,7\), while for \(r=2,4,8\) any nonzero integral lift \(g_A\) would be \(x_3,x_5+x_2x_3,x_9\), whose \(r\)-th square is the indecomposable class \(x_5,x_9,x_{17}\), contradicting \(\Sq^rg_A=i_{A!}w_r(\nu_A)\) being decomposable.

For \((4,7)\) with \(d=4\), the degrees \(0,11,22,24,35\) have total multiplicity \(1+3+5+5+3=17\), exceeding the total multiplicity \(2+3+6+3+2=16\) of their partners \(10,12,23,34,36\). For \((7,15)\) with \(d=15\), \(f_{22}\ge 4-b_6-b_7=2>1\ge f_{45}\). For \(r=s\in\{16,22\}\) with \(d=r\), \(f_{13}=2>1\ge f_{14+h}\). Thus only \(h\in\{4,8,16\}\) remain.

\subsection{Antipodal parity and mod \texorpdfstring{\(2\)}{2} commutator obstruction for \texorpdfstring{\(h=4,8,16\)}{h=4,8,16}}

\begin{lemma}\label{lem:ei-antipodal}
	Suppose \(r=s=d\in\{2,4\}\). After interchanging the two sides if necessary, \(d_Aw_d(\nu_A)=0\) in \(H^0(C;\F_2)\).
\end{lemma}

\begin{proof}
	Work first over \(\Q\). Since \(H^d=H^{d+1}=0\), fiber integration provides coordinates \((p_!,q_!)\) on \(H^d(L)\cong H^d(F)\). By \cite[pp.~435--436]{GH}, the subalgebra generated by \(H^d(F)\) is \(\Q[X,Y]/(X^m,X^2+Y^2)\) with \(m=2\) for \(S^4\times S^4\) and \(m=4\) for \(\mathrm{Sp}(2)/T^2\) and \(A_4(4)\). The lines on which the \(m\)-th power vanishes are spanned by \(X,Y\) and (for \(m=4\)) \(X\pm Y\). The two fiberwise antipodal maps induce \((x,y)\mapsto(-x,y-(q_!e_p)x)\) and \((x,y)\mapsto(x-(p_!e_q)y,-y)\), where \(e_p,e_q\) are the vertical Euler classes. If both integers \(q_!e_p,p_!e_q\) were odd, the product of these unimodular matrices would reduce mod \(2\) to a \(3\)-cycle on \(\F_2^2\setminus\{0\}\), forcing every orbit of rational lines to have cardinality divisible by \(3\), impossible for \(2\) or \(4\) lines. Interchanging sides if necessary, \(q_!e_p\) is even, and reduction mod \(2\) yields \(d_Aw_d(\nu_A)=0\).
\end{proof}

For \(h=4,8\), \autoref{lem:ei-antipodal} implies that \(w_r(\nu_A)\) is a restriction, so \(g_A=0\) over \(\F_2\). Choose \(u_C\in H^r(C)\) with \(d_Cu_C=1\). Write \(w_i=w_i(\nu_C)\) and \(J_C=i_C^*(H^{>0})H^*(C)\). For \(t\in\{h,8\}\) and \(z\in H^{t-s}(C)\), instability reduces the Thom formula to
\begin{equation}\label{eq:ei-square}
	\Sq^t i_{C!}z=i_{C!}(w_sz^2+w_{s+1}\Sq^{t-s-1}z).
\end{equation}
If \(z^2\in J_C\), the right-hand side is decomposable, so for \(t=8\) we get \(i_{C!}z=0\) (since \(\Sq^8x_9=x_{17}\)). For \(z\in H^r(C)\), \(d_C(z^2)=w_r(\nu_A)d_Cz\) implies \(z^2\in J_C\), hence \(i_{C!}z=0\) for \(h=8\). On either diagonal \(r=s=d\in\{2,4\}\), we also have \(g_C=0\): otherwise taking \(t=2d\) and \(z=w_d\) in \eqref{eq:ei-square} would give \(\Sq^{2d}\Sq^dg_C=x_{4d+1}\), contradicting decomposability.

For \(h=4\), we choose \(u_C\) so that \(u_C^2=0\) and \(i_{C!}u_C=0\). For \((1,3)\), \(\nu_C\) is nonorientable and \(\pi_1L\cong\pi_1C\cong\Z\), so \(u_C=w_1\) satisfies \(d_Cu_C=1\), \(u_C^2=0\), and \(i_{C!}u_C=\Sq^1g_C=0\) (since \(H^4=\langle x_2^2\rangle\)). For \((2,2)\), \(w_2(\nu_A)=0\) because \(\Sq^1w_2(\nu_A)=i_A^*g_A=0\) and \(i_A^*x_3\ne 0\); thus \(u_C^2\) is a restriction, which we kill by adding \(i_C^*x_2\) if necessary, and \(\Sq^1i_{C!}u_C=0\) with \eqref{eq:ei-square} gives \(i_{C!}u_C=0\).

For \(h=8\), set \(v_i=w_i(\nu_A)\). Orientability and \(g_A=0\) imply \(v_1=v_5=v_6=0\). The Wu formulas \(v_3=\Sq^1v_2\) and \(\Sq^2v_j=v_2v_j\) (\(j=3,4\)), together with injectivity of \(i_A^*\) in degrees \(2,5\) (and \(6\) when \(r=4\)), force \(v_2=v_3=v_4=0\). Hence \(d_C(u_C^2)=v_r=0\), so \(u_C^2\) is a restriction.

\begin{lemma}\label{lem:ei-commutator}
	For \(h=4,8\), every Jordan block of \(E=d_Cd_A\colon H^*(A;\F_2)\to H^{*-h}(A;\F_2)\) has length divisible by \(16/h\).
\end{lemma}

\begin{proof}
	Put \(u=q^*u_C\), \(B=q^*q_!\), and \(\gamma=q^*w_s\). Let \(\omega\in H^s(L\times_C L;\F_2)\) be the Gysin image of \(1\) under the antidiagonal section of \(\pi_1\colon L\times_C L\to L\). Then \(\pi_{1!}\omega=1\), \(\Delta^*\omega=0\), and \(\omega^2=\omega\pi_1^*\gamma\) even if \(\nu_C\) is nonorientable. Hence \(\pi_2^*z=\pi_1^*z+\omega\pi_1^*B(z)\), and comparing \(\omega\)-coefficients in \(\pi_2^*(fg)=\pi_2^*f\,\pi_2^*g\) yields
	\begin{equation*}
		B(fg)=fB(g)+B(f)g+\gamma B(f)B(g).
	\end{equation*}
	Choose \(b\in H^h(A)\) with \(d_Ab=u_C\). Identifying \(H^*(A)\) with \(\mathcal A=p^*H^*(A)\) gives \(B(b)=u\). For \(h=4\), \(q_!(ub)=u_C^2=0\), so \(ub=q^*z\) with \(z\in H^{8-s}(C)\) satisfying \(z^2\in J_C\); \eqref{eq:ei-square} with \(t=8\) implies \(i_{C!}z=0\), hence \(z=d_Ac\) and \(B(c)=ub\) for some \(c\in\mathcal A^8\).

	Write \(H^*(L)=\mathcal A\oplus u\mathcal A\) and \(B(f)=Df+uEf\) for \(f\in\mathcal A\). Comparing \(u\)-coefficients in \(B^2=0\) yields \(ED=DE\). Writing \(\gamma=a+uv\) with \(a\in\mathcal A^s\) and \(v=d_Cw_s\in\mathcal A^{s-r}\), both \(v\) and \(a\) are restrictions from \(M\), so the \(u\)-coefficients \(P=a\) and \(Q=u^2v\) of \(u\gamma\) and \(u^2\gamma\) are restrictions of positive degree. Comparing \(u\)-coefficients in \(B(bf)=bB(f)+uf+u\gamma B(f)\) produces
	\begin{equation*}
		T:=[E,M_b]=1+M_PD+M_QE.
	\end{equation*}
	Since \(D,E\) are \(H\)-linear and commute, \(T\) commutes with \(E\). Moreover \(T-1\) raises filtration by \(H^{>0}\), hence is nilpotent, so \(T\) is invertible. For \(h=4\), \(B(c)=ub\) similarly implies \([E,M_c]=M_bT\) and \([E^2,M_c]=[E,M_b]T=T^2\). Thus \([E,M_bT^{-1}]=1\) and (for \(h=4\)) \([E^2,M_cT^{-2}]=1\). By \autoref{lem:ei-trace}, every block of \(E\) has even length, and for \(h=4\) every block of \(E^2\) has even length, forcing every block length of \(E\) to be divisible by \(16/h\).
\end{proof}

\begin{proposition}\label{prop:ei}
	The symmetric space \(\mathrm{EI}=E_6/\operatorname{PSp}(4)\) admits no smooth double disk bundle decomposition.
\end{proposition}

\begin{proof}
	For the remaining cases \(h\in\{4,8,16\}\), take \(d=s\) for \(h=4,8\) and \(d=r\) for \(h=16\). By \autoref{lem:ei-commutator} (and directly for \(h=16\)), all pairing distances in \eqref{eq:ei-kernel-cokernel} have the form \(16i+1\) (\(i\ge 1\)), so \(f_{23}\le f_6+f_{40}\). For \(d=1,\ldots,8\):
	\begin{equation*}
		\begin{array}{c|rrrrrrrr}
			d & 1 & 2 & 3 & 4 & 5 & 6 & 7 & 8\\ \hline
			b_{23}+b_{23-d} & 6 & 5 & 6 & 6 & 5 & 7 & 6 & 5\\
			b_6+b_{6-d}+b_{40}+b_{40-d} & 5 & 4 & 5 & 4 & 3 & 5 & 3 & 3
		\end{array}
	\end{equation*}
	For \(d=1,2,4,6,8\) we may choose \(g=0\) (for \(d=8\), \(g_C\ne 0\) implies \(g_A=0\)). For \(d=3,5\) we have \(H^4H^{19}=H^4H^{20}=H^6H^{17}=H^6H^{18}=0\), and for \(d=7\) we have \(H^8H^{16}=0\), so \(\mu_{23}+\mu_{24}=0\) except when \(d=7\), where it is at most \(b_{15}=2\). In every column \(f_{23}>f_6+f_{40}\), a contradiction.
\end{proof}

\section{Classification of irreducible compact symmetric spaces}\label{sec:classification}

In order to prove \autoref{thm:classification}, we need two lemmas.

\begin{lemma}\label{lem:geom-splitting}
	Let \(M\) be a closed simply connected Riemannian manifold. If \(M\) admits either a nonconstant transnormal function or a singular Riemannian foliation of codimension one, then \(M\) admits a smooth double disk bundle decomposition.
\end{lemma}

\begin{proof}
	For a nonconstant transnormal function, this follows from \cite{Wang} and \cite[Propositions~2.1--2.2]{QT} as in the proof of \autoref{cor:levels}.

	Now let \(\mathcal F\) be a singular Riemannian foliation of codimension one. The normal distribution on its regular part is one-dimensional and integrable, so by \cite[\S~2.4 and Theorem~1.2]{Lytchak}, completeness implies that \(\mathcal F\) is polar, and simple connectivity implies that the leaves are closed and the regular part is a simple foliation. Each closed leaf is a compact embedded submanifold by Baire's theorem and local leafwise flows. The leaf space \(M/\mathcal F\) with the quotient metric is Hausdorff \cite[\S~5]{Lytchak}. Near a singular leaf \(P\) (\(\operatorname{codim}P\ge 2\)), each distance sphere in a small normal tube is connected and saturated, and since regular radii are dense, continuity of the quotient map shows that every distance sphere is a single leaf. Thus \(M/\mathcal F\) is a compact connected \(1\)-manifold whose boundary points are the singular leaves. Simple connectivity rules out \(S^1\), so \(M/\mathcal F\) is a closed interval. Absorbing the product region between small tubes about the two end leaves yields the normal disk bundles of the two end leaves glued along their common boundary.
\end{proof}

\begin{lemma}\label{lem:normal-hypersurface}
	Let \(M=G/K\) be a simply connected normal homogeneous space of a compact connected Lie group. If \(M\) admits a compact immersed isoparametric hypersurface without boundary, then \(M\) admits a nonconstant isoparametric function.
\end{lemma}

\begin{proof}
	Let \(j\colon\Sigma\to M\) be the immersion (passing to its compact two-sided cover if necessary). The condition on constant mean curvature of parallel hypersurfaces agrees with \cite[Theorem~2.4]{HLO} in codimension one. Composing parallel transport \(L^2([0,1],\mathfrak g)\to G\) with \(G\to G/K\) defines a Riemannian submersion with minimal fibers \cite[\S~5]{HLO}, so \cite[Theorem~5.5]{HLO} implies that the parallel submanifolds of \(j(\Sigma)\) form a global foliation of \(M\). By \cite[Theorem~7.6]{HLO}, the algebra \(\mathcal A\) of leafwise constant finite sums of Laplace eigenfunctions on \(M\) is a polynomial algebra on one eigenfunction \(u\). Since \(\Delta\mathcal A\subset\mathcal A\) \cite[Theorem~7.1]{HLO}, \(2\|\nabla u\|^2=\Delta(u^2)-2u\Delta u\in\R[u]\), so \(u\) is a nonconstant isoparametric function.
\end{proof}

\begin{proof}[Proof of \autoref{thm:classification}]
	By the structure theorem for compact symmetric spaces \cite[Lemma~14]{HQ}, \(\widetilde M\) is compact and \(\widetilde M\to M\) is a finite covering.

	Suppose first that \(\widetilde M\in\{\mathrm{EI},\mathrm{EV},\mathrm{EVI},\mathrm{EVII},\mathrm{EVIII},\mathrm{EIX},E_7,E_8\}\). Then \(\widetilde M\) admits no smooth double disk bundle decomposition by \autoref{thm:main}, \autoref{thm:subtorus}, and \autoref{prop:ei}. Lifting along \(\widetilde M\to M\) via \autoref{lem:ddbd-lift} rules out \textup{(i)}. Lifting a transnormal function or a codimension-one singular Riemannian foliation to \(\widetilde M\) and applying \autoref{lem:geom-splitting} rules out \textup{(v)} and \textup{(vi)}, hence also \textup{(ii)} and \textup{(iv)}. For \textup{(iii)}, pulling back a compact immersed isoparametric hypersurface to \(\widetilde M\) (whose irreducible symmetric metric is normal homogeneous up to scale) contradicts \autoref{lem:normal-hypersurface} and \autoref{lem:geom-splitting}.

	Conversely, suppose \(\widetilde M\) is not one of the eight excluded spaces. We exhibit an isometric cohomogeneity-one action on \(\widetilde M\) by a connected compact subgroup of its transvection group. For group-type spaces, use \cite[Lemma~3.2]{DGK}; for rank-one spaces (including \(\mathrm{FII}\)), use the isotropy action. For all remaining spaces \(\widetilde M=G/K\) in Cartan's list \cite[Ch.~X, \S~6]{Helgason}, the connected lift of \(H\) in the table below acts with cohomogeneity one by \cite[Tables~1--2]{KollrossClass}:
	\begin{equation*}
		\begin{array}{lll}
			\text{Type of }G/K & G & H\\ \hline
			\mathrm{AI},\mathrm{AIII} & \mathrm{SU}(n) & \mathrm S(\mathrm U(1)\times\mathrm U(n-1))\\
			\mathrm{AII} & \mathrm{SU}(2n) & \mathrm S(\mathrm U(2)\times\mathrm U(2n-2))\\
			\mathrm{BDI} & \mathrm{SO}(n) & \mathrm{SO}(n-1)\\
			\mathrm{CI},\mathrm{CII} & \mathrm{Sp}(n) & \mathrm{Sp}(1)\times\mathrm{Sp}(n-1)\\
			\mathrm{DIII} & \mathrm{SO}(2n) & \mathrm{SO}(2)\times\mathrm{SO}(2n-2)\\
			\mathrm{EII},\mathrm{EIII} & E_6 & F_4\\
			\mathrm{EIV} & E_6 & \mathrm{SU}(6)\cdot\mathrm{SU}(2)\\
			\mathrm{FI} & F_4 & \mathrm{Spin}(9)\\
			G_2/\mathrm{SO}(4) & G_2 & \mathrm{SU}(3)
		\end{array}
	\end{equation*}
	Global symmetry of \(M\) ensures that each geodesic symmetry of \(\widetilde M\) covers that of \(M\), so the connected transvection group of \(\widetilde M\) normalizes hence centralizes the deck group \cite[Lemma~14]{HQ}. The cohomogeneity-one action therefore descends to \(M\). Its orbit space is a closed interval \([0,\ell]\) (since \(\pi_1(M)\) is finite), so the slice theorem implies \textup{(i)}, the principal orbits yield \textup{(iii)}, the orbit decomposition shows \textup{(vi)}, and \(f=\cos(\pi t/\ell)\) (where \(t\) is the arc-length orbit projection) is a smooth nonconstant isoparametric function on \(M\), establishing \textup{(iv)} and \textup{(v)}.
\end{proof}

\subsection*{Acknowledgments}
The second and fifth authors, Jianquan Ge and Zizhou Tang, first encountered Grove's double soul conjecture many years ago while exploring how the theory of transnormal functions might help resolve the smooth four-dimensional Poincar\'{e} conjecture, and thank Prof. Karsten Grove for helpful discussions. The third author, Chao Qian, first learned about the question of whether \(E_7\) and \(E_8\) admit double disk bundle decompositions from Martin Kerin, and he is very grateful to Martin Kerin for sharing this question. After completing this preprint, we received a preprint of Ravi Shankar \cite{Shankar}, who independently proved that the Hermitian symmetric space \(E_7/(E_6\cdot S^1)\) admits no double disk bundle decomposition. We also thank Ravi Shankar for generously sharing with us the idea of using subtorus quotients to obtain further consequences, which we had also found independently.

\subsection*{AI Usage Disclosure}
The initial discovery of the counterexample \(E_8/\mathrm{HSpin}(16)\) was made by the authors. Subsequently, we used AI tools to assist with routine computations. Under the authors' direction, AI was also used as an exploratory aid to investigate potential double disk bundle structures associated with \(E_8\) and \(E_7\), which contributed to identifying the obstruction construction presented in this paper. All calculations, constructions, and proofs were independently verified by the authors, who take full responsibility for the mathematical rigor and correctness of the results.


\begin{thebibliography}{DGK23}
\footnotesize
\setlength{\emergencystretch}{2em}
\setlength{\itemsep}{2pt}

\bibitem[Bot58]{Bott}
Raoul Bott, \emph{The space of loops on a Lie group}, Michigan Math. J. \textbf{5} (1958), no.~1, 35--61, [doi:10.1307/mmj/1028998010].

\bibitem[Bou02]{Bourbaki}
Nicolas Bourbaki, \emph{Lie Groups and Lie Algebras, Chapters 4--6}, Elements of Mathematics, Springer-Verlag, Berlin, 2002.

\bibitem[CG72]{CG}
Jeff Cheeger and Detlef Gromoll, \emph{On the structure of complete manifolds of nonnegative curvature}, Ann. of Math. (2) \textbf{96} (1972), no.~3, 413--443, [doi:10.2307/1970819].

\bibitem[Cho15]{Choi}
Younggi Choi, \emph{The module category weight of compact exceptional Lie groups}, Topol. Methods Nonlinear Anal. \textbf{45} (2015), no.~1, 157--168, [doi:10.12775/TMNA.2015.009].

\bibitem[DeV23]{DeVito}
Jason DeVito, \emph{Counterexamples to the nonsimply connected double soul conjecture}, Pacific J. Math. \textbf{325} (2023), no.~2, 239--254, [doi:10.2140/pjm.2023.325.239].

\bibitem[DGK23]{DGK}
Jason DeVito, Fernando Galaz-Garc\'ia, and Martin Kerin, \emph{Manifolds that admit a double disk-bundle decomposition}, Indiana Univ. Math. J. \textbf{72} (2023), no.~4, 1503--1551, [doi:10.1512/iumj.2023.72.9408].

\bibitem[DZ14]{DZ}
Haibao Duan and Xuezhi Zhao, \emph{Schubert calculus and the Hopf algebra structures of exceptional Lie groups}, Forum Math. \textbf{26} (2014), no.~1, 113--139, [arXiv:0903.4501].

\bibitem[EKS03]{EKS}
Jost-Hinrich Eschenburg, Andreas Kollross, and Krishnan Shankar, \emph{Free, isometric circle actions on compact symmetric spaces}, Geom. Dedicata \textbf{102} (2003), 35--44.

\bibitem[Fei79]{Feinberg}
Robert B. Feinberg, \emph{The identity as a matrix commutator}, Linear Multilinear Algebra \textbf{7} (1979), no.~2, 121--122.

\bibitem[FHT01]{FHT}
Yves F\'elix, Stephen Halperin, and Jean-Claude Thomas, \emph{Rational Homotopy Theory}, Graduate Texts in Mathematics, vol.~205, Springer, New York, 2001, [doi:10.1007/978-1-4613-0105-9].

\bibitem[Fra25]{Franz}
Matthias Franz, \emph{An $A_\infty$-version of the Eilenberg--Moore theorem}, Higher Structures \textbf{9} (2025), no.~2, 136--167, [doi:10.21136/HS.2025.13].

\bibitem[GR15]{GR}
Jianquan Ge and Marco Radeschi, \emph{Differentiable classification of $4$-manifolds with singular Riemannian foliations}, Math. Ann. \textbf{363} (2015), no.~1--2, 525--548, [doi:10.1007/s00208-015-1180-5].

\bibitem[GT13]{GT}
Jianquan Ge and Zizhou Tang, \emph{Isoparametric functions and exotic spheres}, J. Reine Angew. Math. \textbf{683} (2013), 161--180, [doi:10.1515/crelle-2012-0005].

\bibitem[Gro02]{Grove}
Karsten Grove, \emph{Geometry of, and via, symmetries}, in \emph{Conformal, Riemannian and Lagrangian Geometry}, University Lecture Series, vol.~27, American Mathematical Society, Providence, RI, 2002, pp.~31--53, [doi:10.1090/ulect/027/02].

\bibitem[GH87]{GH}
Karsten Grove and Stephen Halperin, \emph{Dupin hypersurfaces, group actions and the double mapping cylinder}, J. Differential Geom. \textbf{26} (1987), no.~3, 429--459, [doi:10.4310/jdg/1214441486].

\bibitem[GW14]{GW}
Karsten Grove and Burkhard Wilking, \emph{A knot characterization and $1$-connected nonnegatively curved $4$-manifolds with circle symmetry}, Geom. Topol. \textbf{18} (2014), no.~5, 3091--3110, [doi:10.2140/gt.2014.18.3091].

\bibitem[HQ18]{HQ}
Bernhard Hanke and Peter Quast, \emph{\(\Gamma\)-structures and symmetric spaces}, Algebr. Geom. Topol. \textbf{18} (2018), no.~2, 877--895, [arXiv:1602.06753v3].

%\bibitem[Hat]{HatcherSS}
%Allen Hatcher, \emph{The Serre spectral sequence}, Chapter~1 of \emph{Spectral Sequences in Algebraic Topology}, online notes.

\bibitem[HLO06]{HLO}
Ernst Heintze, Xiaobo Liu, and Carlos Olmos, \emph{Isoparametric submanifolds and a Chevalley-type restriction theorem}, in \emph{Integrable Systems, Geometry, and Topology}, AMS/IP Stud. Adv. Math., vol.~36, Amer. Math. Soc., Providence, RI, 2006, pp.~151--190.

\bibitem[Hel78]{Helgason}
Sigurdur Helgason, \emph{Differential Geometry, Lie Groups, and Symmetric Spaces}, Pure Appl. Math., vol.~80, Academic Press, New York, 1978.

\bibitem[Ish77]{Ishitoya}
Kiminao Ishitoya, \emph{Cohomology of the symmetric space \(\mathrm{EI}\)}, Proc. Japan Acad. Ser. A Math. Sci. \textbf{53} (1977), no.~2, 56--60.

\bibitem[Kac68]{Kachi}
Hideyuki Kachi, \emph{Homotopy groups of compact Lie groups $E_6$, $E_7$ and $E_8$}, Nagoya Math. J. \textbf{32} (1968), 109--139, [doi:10.1017/S0027763000026611].

\bibitem[KOT15]{KOT}
Shizuo Kaji, Akihiro Ohsita, and Stephen Theriault, \emph{Mod $p$ decompositions of the loop spaces of compact symmetric spaces}, Algebr. Geom. Topol. \textbf{15} (2015), no.~3, 1771--1811, [doi:10.2140/agt.2015.15.1771].

\bibitem[Kol02]{KollrossClass}
Andreas Kollross, \emph{A classification of hyperpolar and cohomogeneity one actions}, Trans. Amer. Math. Soc. \textbf{354} (2002), no.~2, 571--612.

\bibitem[Kol09]{Kollross}
Andreas Kollross, \emph{Low cohomogeneity and polar actions on exceptional compact Lie groups}, 2009, [arXiv:0804.1677].

\bibitem[KNT12]{KNT}
J\'ulius Korba\v s, Aniruddha C. Naolekar, and Ajay Singh Thakur, \emph{Characteristic rank of vector bundles over Stiefel manifolds}, Arch. Math. (Basel) \textbf{99} (2012), 577--581.

\bibitem[LM09]{LM}
Peter J. Littig and Stephen A. Mitchell, \emph{Generating varieties for affine Grassmannians}, 2009, [arXiv:0810.3266].

\bibitem[Lyt10]{Lytchak}
Alexander Lytchak, \emph{Geometric resolution of singular Riemannian foliations}, Geom. Dedicata \textbf{149} (2010), 379--395, [arXiv:0904.2019].

\bibitem[Mil63]{Milnor}
John Milnor, \emph{Morse Theory}, Annals of Mathematics Studies, no.~51, Princeton University Press, Princeton, NJ, 1963.

\bibitem[MM65]{MM}
John W. Milnor and John C. Moore, \emph{On the structure of Hopf algebras}, Ann. of Math. (2) \textbf{81} (1965), no.~2, 211--264, [doi:10.2307/1970615].

\bibitem[MS74]{MS}
John W. Milnor and James D. Stasheff, \emph{Characteristic Classes}, Annals of Mathematics Studies, no.~76, Princeton University Press, Princeton, NJ, 1974.

\bibitem[MNT77]{MNT}
Mamoru Mimura, Goro Nishida, and Hirosi Toda, \emph{Mod $p$ decomposition of compact Lie groups}, Publ. Res. Inst. Math. Sci. \textbf{13} (1977), no.~3, 627--680, [doi:10.2977/PRIMS/1195189602].

\bibitem[NS24]{NS}
Frank Neumann and Markus Szymik, \emph{Preludes to the Eilenberg--Moore and the Leray--Serre spectral sequences}, Doc. Math. \textbf{29} (2024), no.~6, 1319--1339, [doi:10.4171/DM/978].

\bibitem[QT15]{QT}
Chao Qian and Zizhou Tang, \emph{Isoparametric functions on exotic spheres}, Adv. Math. \textbf{272} (2015), 611--629, [doi:10.1016/j.aim.2014.12.020].

\bibitem[Sha26]{Shankar}
Krishnan Shankar, \emph{A counterexample to the double soul conjecture}, preprint, December 2026.

\bibitem[Wan87]{Wang}
Qi-Ming Wang, \emph{Isoparametric functions on Riemannian manifolds}, Math. Ann. \textbf{277} (1987), no.~4, 639--646, [doi:10.1007/BF01457863].

\bibitem[Yok25]{Yokota}
Ichiro Yokota, \emph{Exceptional Lie groups}, Lecture Notes in Math., vol.~2369, Springer, Cham, 2025.

\end{thebibliography}
\end{document}